\documentclass[11pt,letterpaper]{amsart}
\usepackage{amsmath}
\usepackage{amssymb}
\usepackage{xcolor}
\usepackage{tikz}

\newtheorem{thm}{Theorem}[section]
\newtheorem{lem}[thm]{Lemma}
\newtheorem{defn}[thm]{Definition}

\newtheorem{cor}[thm]{Corollary}

\newtheorem{rem}[thm]{Remark}

\newtheorem{otherth}{\bf Theorem}
\newtheorem{otherp}{\bf Proposition}
\newtheorem{otherl}{\bf Lemma}

\newcommand{\C}{{\mathbb C}}

\newcommand{\D}{{\mathbb D}}
\newcommand{\R}{{\mathbb R}}

\newcommand{\N}{{\mathbb N}}

\newcommand{\om}{\omega}

\numberwithin{equation}{section}

\allowdisplaybreaks

\title[Derivatives of the Bergman kernel in large Bergman spaces]
{Estimates for the derivatives of the Bergman kernel in large Bergman spaces and applications to operator theory}

\author{H. Arroussi}
\address{Department of Mathematics and Statistics, University of Helsinki, P.O. Box 68, 00014 Helsinki, Finland}
\email{arroussihicham@yahoo.fr}

\author{J. Taskinen}
\address{Department of Mathematics and Statistics, University of Helsinki, P.O. Box 68, 00014 Helsinki,
Finland}
\email{jari.taskinen@helsinki.fi}
\author{J. A. Virtanen}
\address{University of Eastern Finland, Finland; University of Reading, England; University of Helsinki, Finland}



\thanks{The first named author and (partially) the second named author, were supported by the Horizon 2022 research and 
innovation programme of the European Union under the Marie Skłodowska-Curie Grant no.\,101109510. The third author was supported in part by Engineering and Physical Sciences Research Council (EPSRC) grant EP/Y008375/1 and the Research Council of Finland grant 375631.}

\begin{document}
\begin{abstract}
We prove near diagonal  pointwise  estimates for derivatives of the Bergman kernel in large Bergman spaces $A_\omega^p$ on the unit disc $\D$. As applications, we characterize, in large  Bergman spaces, the boundedness and compactness of the generalized weighted composition operator $D^n_{\phi,u}f = u f^{(n)}\circ \phi$ , where $\phi:\D \to \D$ and $u: \D \to \C$ are analytic. We also describe bounded and compact differentiation operators $D^n: A^p_\omega\rightarrow L^q_{\mu}$, where $\mu $ is a positive Borel measure, and thus  generalize the embedding theorems of Luecking and criteria for Carleson measures of Pau and Pela\'ez.
\end{abstract}

\maketitle

\section{Introduction and main results}  \label{sec0}
In this paper we will derive pointwise  estimates for derivatives of the Bergman kernel
in large Bergman spaces $A_\omega^p$ on the unit disc $\D
= \{ z \in \C \, : \, |z| < 1\}$ of the complex plane and present applications to 
embedding theorems and weighted composition operators. The Bergman kernel  $K_z$ is
the integral kernel of the orthogonal (Bergman) projection $P_\omega$  from $L_\omega^2$ onto $A_\omega^2$, 
where the $L^p$-space is defined, for  $0< p < \infty$, the normalized area measure on   $dA = \pi^{-1} dr d\theta$  and a weight function $\omega$, 
via the norm 
\[
\|f \|^p_{A^p_{\omega}} =\int_{\D}|f(z)|^p  \,\omega(z)^{p/2}\, dA(z) < \infty,
\]
and the weighted Bergman space $A^p_{\omega}$ is the closed subspace of $L_\omega^p$ 
consisting of analytic functions; see the end of this section for unexplained notation. We also use the space $A^\infty_\omega$ of analytic functions $f$ on $\D$
for which
$$
\|f\|_{A^\infty_\omega}
=\sup_{z\in\D}|f(z)|\omega(z)^{1/2}<\infty.
$$
The existence of the kernel for the projection 
$P_\omega$ follows from the boundedness of the point evaluation functionals in the space
$A_\omega^2$. We fix the notation for the kernel by writing
\begin{equation}
P_\omega f(z) = \int_\D  f(\zeta ) \overline{ K_z(\zeta)} \omega(\zeta) dA (\zeta), \ \ \ 
f\in L_\omega^2, \ z \in \D,
\end{equation}
where the overline denotes the complex conjugate. 
Accordingly, the kernel $K_z$ is reproducing, that is, there holds $f(z)=\langle f, 
K_ z \rangle _{\omega}$ for all $f\in A^2_\omega$ and $z \in \D$, where we denote the standard dual
pairing of $L_\omega^p$-spaces by 
\begin{equation}
\langle f,g \rangle_{\omega}=\int_{\D} f(z)\,\overline{g(z)} \,\omega(z)\,dA(z). \label{def:dual}
\end{equation}

Pointwise estimates for the Bergman kernel are often difficult to obtain, except in the simplest cases of domains 
and weights.  However, such estimates are crucial for a number of central questions 
in operator theory of Bergman and related spaces, for example, in the study
of the boundedness of the Bergman projection in function spaces other than $A_\omega^2$
and in the applications to Toeplitz and Hankel operators. Many questions still remain
open, even in the case of doubling weights, but in this paper the focus is on a class 
${\mathcal W}$ of  rapidly decreasing weights generating so called large Bergman spaces, see below 
for the definition. Pointwise estimates for the kernel in large Bergman spaces
have been obtained e.g. in \cite{xiaof}. Here, we complement these results in Theorem \ref{nsl}, which 
contains a novel pointwise near diagonal estimate for the derivatives of $K_z$ of an arbitrary order. The result is also motivated by applications to weighted composition 
operators and embedding theorems, see Theorems \ref{main1},  \ref{thm:diff1},
\ref{thm:diff2} and \ref{thm:diff3}. See also Remark \ref{rem5.2} for connections to Littlewood-Paley-type inequalities.

Let us introduce the classes of rapidly decreasing weights to be considered. By a radial function 
$f$ on $\D$ we mean a function such that $f(z) = f(|z|)$ for almost all $z \in \D$.

\begin{defn}  \label{def1.1} 
$(i)$ We say that a radial positive function $\tau \in C^1(\D)$ belongs to the class $\mathcal{T}$,
if it decreases to zero as $|z|\to 1$, satisfies $\lim_{r\to 1} \tau'(r)=0$ and, moreover, there is 
a constant $C>0$ such that $\tau(r)(1-r)^{-C}$ increases for $r$ close to $1$ or if 
$\tau'(r)\log \left(\tau(r)\right) \rightarrow 0$ as $r\to 1$. 

\noindent $(ii)$ 
We say that a weight $\omega$ on $\D$ belongs to the class $\mathcal{W}$, if it is
of the form $\omega(z)=e^{-2\varphi(z)}$,  where $\varphi\in C^2(\D)$ is  a real-valued, radial function  
and satisfies $\left(\Delta\varphi(z)\right)^{-1/2}\asymp \tau(z)$ for some 
radial positive function $\tau(z) \in \mathcal{T}$. 
\end{defn}

Here, $\Delta$ is the Laplacian in the real  coordinates. The prototype of the weights $\mathcal{W}$ 
is the exponential type weight
\begin{equation}\label{eqn:Exp}
	\omega_{a,b}(z) = \exp\left(\frac{-b}{(1-|z|^2)^a}\right),   
	\quad  b,a > 0 .
\end{equation}
The class $\mathcal{W}$ and other related weight classes appear in the study of various 
operators on $A^p_\omega$, such as Bergman projections~\cite{xiaof}, 
Hankel operators~\cite{GP1, HP2021, LR1}, integration operators~\cite{const2010, D2, PP1, PP2}, Toeplitz operators~\cite{J-H, ST}, differentiation operators $D^n$~\cite{PR2015} and weighted composition operators $M_uC_{\phi}$~\cite{Hi, DLS2020}. 

\begin{defn}  \label{def1.2}
For $\omega=e^{-2\varphi}\in\mathcal W$, define
\begin{equation}\label{def:R}
    R(r)=\frac{1}{1+\varphi'(r)},\qquad 0\le r<1,
\end{equation}
and extend $R$ radially, i.e. $R(z):= R(|z|)$ for $z\in\D$.
\end{defn}

The function $R$ is related to the distortion function $\psi_\omega$
introduced in \cite{Sis}; see also \cite{PP1}. With the convention
$$
    \psi_\omega(r)=\frac{1}{\omega(r)}\int_r^1\omega(s)\,ds,
$$
we have $R(r)\sim1/\varphi'(r)\sim2\psi_\omega(r)$ as $r\to1$;
see Lemma~\ref{lem:scales}. Thus $R$ and $\psi_\omega$ are comparable on
$[0,1)$ and play the same role in Remark~\ref{rem5.2} and in the
Littlewood--Paley formula, Theorem~1.1 of \cite{PaPe} (or Theorem~B in
\cite{PP1}).

Let us now formulate the first main theorem of the paper. It provides key estimates for the 
$n$th complex derivative  $k_{p,z}^{(n)}$ of the normalized reproducing kernel $k_{p,z}$ in $A^p_{\om}$,  
\begin{equation}
k_{p,z}= {K_z} / \|K_z\|_{A^p_{\om}}, \ \ \ \  z\in \D.  \label{def:k}
\end{equation}
For $p=\infty$, we use the normalization
$$
k_{\infty,z}=\frac{K_z}{\|K_z\|_{A^\infty_\omega}},\qquad z\in\D.
$$
Here and in what follows, we also write
\begin{equation}
V_{n,p}(z)= \tau(z)^{- 2/p} R(z)^{-n } \ 
\ \ \mbox{for all } z \in \D, n \in \N_0 \label{def:V}
\end{equation}
and, for a given parameter $\delta \in (0,1) $ and $z \in \D$,  
\begin{equation}
D_\delta (z) = \{ \zeta \in \D \, : \, |\zeta - z|  < \delta \tau(z) \} .  \label{11}
\end{equation}

\begin{thm} \label{nsl} 
Let $ 0 < p < \infty$ and $\omega \in \mathcal W$. For every  $n\in \mathbb{N}_0 = \{ 0,1,2,\ldots\}$, there exist constants
$\delta(n) > 0$, $r_n\in[0,1)$, and $C_n' \geq C_n>0$ such that for all $z\in\D$ with $|z|\ge r_n$ there holds
\begin{equation}
\begin{split}
&  C_n V_{n,p}(z) 
\leq |k^{(n)}_{p,z}(\zeta)| \, \omega(\zeta)^{1/2} 
\leq  C_n'  V_{n,p}(z)   \label{e:th1.1}
\end{split}
\end{equation}
for all $\zeta \in D_{\delta(n)}(z)$. The upper estimate holds for every $z\in\D$, and $r_0=0$.
\end{thm}

Our results reveal the effect of the differentiation of the kernel in near diagonal estimates, since
\eqref{e:th1.1} implies 
\begin{equation}
|K_z^{(n)}(\zeta)| \asymp R(z)^{-n} |K_z(\zeta)|, \ \ {|z|\ge r_n}, \ \zeta \in D_{\delta(n)}(z),
\end{equation}
see Corollary \ref{newcor}.

As an application of the previous theorem, we will provide a unified approach to the study of the differentiation
and weighted composition operators in $A^p_\omega$ by considering  operators $D^n_{\phi, u}$ defined by
\begin{equation}\label{e:D}
	D^n_{\phi,u}f(z)=M_u C_\phi D^n f (z)=u(z) f^{(n)}(\phi(z)), \quad f\in H(\D), \ z \in \D,
\end{equation}
where $\phi$ is an analytic self-map of $\D$, $u \in H(\D)$ and $n\in \mathbb{N}_0$. We call $D^n_{\phi, u}$
a generalized weighted composition operator. Notice that $D^0_{\phi, 1}$ is the classical composition operator $C_\phi$, 
$D^0_{\phi, u}$ is the weighted composition operator $u C_\phi$, and $D^n_{\mathrm{id}, 1}$ is the differentiation 
operator. Recently, in~\cite{liu}, boundedness and compactness of the operator $D^n_{\phi,u}$ were characterized in 
the case of the Bergman spaces $A^p_v$ with doubling weights $v$. 
An application of Theorem \ref{nsl} extends these  results to the class large Bergman spaces 
with weights ${\mathcal W}$. 
The mentioned properties are  characterized in terms of the integral transform 
\begin{equation}\label{e:IT}
B^n_{\phi,p,q}(|u|)(z)=\int_{\D} |k^{(n)}_{p,z}(\phi(\zeta))|^q\,|u(\zeta)|^q\,
\omega(\zeta)^{q/2}\,dA(\zeta),\quad z\in \D,
\end{equation}
which can be considered as a generalized Berezin transform.

\begin{thm}\label{main1}
Let $\omega\in{\mathcal W}$, 
$n \in \mathbb{N}_0$, and assume that $\phi$ is an analytic self-map of  the open unit disk $\D$ and  $u \in H(\D).$  

\smallskip

\noindent (i) Let  $0< p\le q<\infty$. Then the  operator 
$D^n_{\phi,u} : A^p_{\omega} \rightarrow A^q_{\omega} $ is bounded if and only if $B^n_{\phi,p,q}(|u|)\in L^{\infty}$, 
and it is compact if and only if $\lim\limits_{|z|\rightarrow1^-} B^n_{\phi,p,q}(|u|)(z) = 0$. For the operator norm, we have 
the estimate
\begin{equation}\label{e:norm1}
	\|D^n_{\phi,u}\|^{{q}} \asymp \|B^n_{\phi,p,q}(|u|)\|_{L^{\infty}}.
\end{equation}

\smallskip

\noindent
(ii) For $0 <q < p\le\infty$, the  operator $ D^n_{\phi,u} : A^p_{\omega} \rightarrow A^q_{\omega} $ is bounded if and only if it is compact, which is equivalent to $B^n_{\phi,p,q}(|u|)\in L^s(\D, d\lambda)$,
where $d\lambda = \tau^{-2}dA$ and $s = p/(p-q)$ when $p<\infty$ and $s=1$ when $p=\infty$. 
For the operator norm, we have 
\begin{equation}\label{e:norm2}
	\|D^n_{\phi,u}\|^q \asymp \|B^n_{\phi,p,q}(|u|)\|_{L^s(\D, d\lambda)} .
\end{equation}

\end{thm}

In addition, in Section~\ref{embedding}, we extend the embedding theorems of Luecking~\cite{Lue1} from the standard weighted Bergman spaces $A^p_\alpha$ to setting of large Bergman spaces $A^p_\omega$. Our characterizations should also be compared with those of \cite{PR2015} that deal with Bergman spaces induced by doubling weights. Our method, based on pointwise estimates for the derivatives of the reproducing kernel, is different from those in the mentioned references. For one more approach to related questions in large Bergman spaces, see \cite{BLT}, \cite{BLT1}.

The paper is organized as follows. In the next section we will discuss theory of exponential weights in more detail. 
In particular, we consider coverings of the disc $\D$ by sets $D_\delta(z)$ with centers in a $(\delta,\tau)$-lattice
and prove in Lemma \ref{lem:subHarmP2} a subharmonicity estimate for the derivatives of analytic functions belonging to the 
large Bergman space $A_\omega^p$. With the help of these preliminaries we can give the proof of 
Theorem \ref{nsl} in Section \ref{sec3}. Section \ref{sec4} contains some more preliminaries for the remaining
main results, involving a generalized Berezin transform. In Section~\ref{embedding}, we will establish embedding theorems on $A^p_\omega$, which generalize the characterization of bounded differentiation operators from the case of doubling weights~\cite{liu} to the weights in ${\mathcal W}$. Section~\ref{proof of main1} contains the proof of Theorem~\ref{main1}. 

{\bf Notation.}  We write $\mathbb{N}=\{1,2,3, \ldots\}$ and $\mathbb{N}_0 = \mathbb{N} \cup \{0 \}$. Given real 
valued  functions or expressions $a$ and $b$, depending on some variables or parameters, we denote  $a \lesssim b$ if 
there is a  constant $C > 0$, independent of the mentioned  variables or parameters, such that $a \le C b$. 
Similarly, we write  $a \asymp b$ if $a \lesssim b$ and $b \lesssim a.$ By $C, C_1, c$, respectively, $C_M$ etc., we denote generic positive constants (resp. constants depending on a parameter $M$), the exact values of which may vary from place 
to place.

For an analytic function $f$ and $n \in \mathbb{N}$, we denote by $f^{(n)}$ the $n$th complex derivative (also
$f'$, if $n=1$). For a radial, differentiable function $\varphi$, $\varphi'$ denotes the partial derivative
in the radial direction. 
The space of all analytic functions on the unit disk $\D$ is denoted by $H(\D)$. The unweighted $L^p$-sapces of $p$-integrable 
functions with respect to $dA$ on $\D$ are denoted by $L^p$, $0 < p < \infty$, and $L^\infty $ stands for the Banach space of 
essentially bounded functions, endowed with the unweighted sup-norm. By $\ell^p$ we denote the Banach space of $p$-summable sequences of 
complex numbers. Further notation can be found for example in the monograph \cite{Zhu}.

\section{Preliminaries}   \label{sec2}

In this section we review a number of preliminary results related to the weight class
$\mathcal{W}$ and the Bergman kernels in the corresponding weighted spaces. At the end of the section we prove Lemma~\ref{lem:subHarmP2}, which is one of the essential observations for the main results.

We start by the remark that if $\tau \in \mathcal{T}$, then $\tau$ also satisfies the relations
\begin{equation}\label{e:A}
	\tau(z)\le c_ 1\,(1-|z|)\quad \text{\rm for all}\ z\in\D
\end{equation}
and
\begin{equation}\label{e:B}
	|\tau(z)-\tau(\zeta)|\le c_ 2\,|z-\zeta| \quad \text{\rm for all}\ z,\zeta\in \D,
\end{equation}
for some constants $c_1$ and $c_2$. For these constants, we set 
\begin{equation}
 	m_\tau : =  \tfrac14{\min(1, c_1^{-1}, c_2^{-1})}.  \label{def:mm}
\end{equation}
It follows from \eqref{11}, \eqref{e:A} and \eqref{e:B} that
\begin{equation}\label{eqn:asymptau}
 \frac{1}{2}\,\tau(z)\leq \tau(\zeta) \leq  2 \,\tau(z) \quad \text{\rm for all}\ \zeta\in D_\delta(z),
\end{equation}
whenever $\delta \in (0, m_\tau).$ These inequalities will be used frequently in what follows.

We remark that in the literature, e.g. \cite{AT} and the references therein, functions $\tau$ satisfying \eqref{e:A} and \eqref{e:B} are defined to
form a function class $\mathcal{L} \supset \mathcal{T}$, and a  class $\mathcal{L}^*$ of exponentially decreasing weights
is defined with the help of $\mathcal{L}$. There holds the relation $\mathcal{W} \subset \mathcal{L}^*$.
Some of the results in this section have been formulated and proved for these larger classes, see for example
\cite[Lemma 2.1]{PP1}.

We will need the following lemma on coverings, due to Oleinik in \cite{O}.

\begin{otherl}\label{lem:Lcoverings}
Let $\tau \in \mathcal{T}$, and let $\delta\in (0,m_{\tau})$. Then there exists
a sequence of points $\{z_j\}_{j=1}^\infty \subset \D$ such that the following
conditions are satisfied:
\begin{enumerate}
\item[$(i)$] \,$z_k\notin D_\delta(z_j)$, if $k\neq j$,

\item[$(ii)$] \, $\bigcup_j D_\delta(z_j)=\D$,

\item[$(iii)$] \, $\widetilde{D}_\delta(z_j)\subset
D_{3\delta}(z_j)$, where $\widetilde{D}_\delta(z_j)=\bigcup_{z\in D_\delta(z_j)}D_\delta(z)$, for all
$j \in \N$,

\item[$(iv)$] \,$\big \{D_{3\delta}(z_j)\big \}$ is a
covering of $\D$ of finite multiplicity $N$.
\end{enumerate}
\end{otherl}
The multiplicity $N$   is independent of $\delta$, and it is not difficult to see that one can take, 
for example, $N=256$. Any sequence satisfying the conditions in Lemma \ref{lem:Lcoverings} will be called a 
$(\delta,\tau)$-\emph{lattice}. Note that $|z_j|\to 1^{-}$ as $n\to \infty.$ In what follows, the sequence 
$\{z_j\}_{j=1}^\infty$ 
will always refer to the sequence chosen in Lemma \ref{lem:Lcoverings}.

The following norm estimates for the reproducing kernel $K_z$, valid for all $z\in\D$, can be found in \cite{BDK,LR1,PP1} when 
$p=2$ and in \cite{xiaof} when $p>0$, while for the estimate for the points close to the diagonal, see \cite[Lemma 3.6]{LR2} or 
\cite{Hi}.

\begin{otherth}\label{RK-PE}
Let $\om\in \mathcal{W}$.
\begin{enumerate}
\item[(a)] For  $\om\in \mathcal{W}$ and $0< p< \infty$, one has
\begin{equation}\label{Eq-NE}
\|K_z\|_{A^p_{\omega}}   \asymp  \omega(z)^{-1/2}\, \tau(z)^{2(1-p)/p},\qquad z\in \D,
\end{equation}
and
\begin{equation}\label{Eq-INF}
\|K_z\|_{A^\infty_{\omega}}   \asymp  \omega(z)^{-1/2}\, \tau(z)^{-2},\qquad z\in \D.
\end{equation}
\item[(b)] There exists a constant  $d > 0 $ such that, for $0<\delta< d$, we have
\begin{equation}\label{RK-Diag}
|K_ z(\zeta)| \asymp \|K_ z\|_{A^2_{\omega}}\cdot \|K_{\zeta}\|_{A^2_{\omega}} ,\qquad \zeta \in D_\delta(z).
\end{equation}
\end{enumerate}
\end{otherth}

The next result generalizes the statement (a) of the previous theorem. 
 
\begin{otherl}\label{nEstim}
Let $0<p<\infty$, $\beta\in\R$ and $\omega\in \mathcal W$.  Then,
\begin{equation}\label{Eq-NE1}
	\int_{\D} |K_{z}(\zeta)|^p\,\omega(\zeta)^{p/2}\,\tau(\zeta)^{\beta}\,dA(\zeta) \asymp \om(z)^{-p/2}\, \tau(z)^{2(1-p)+\beta}, \quad z\in\D.
\end{equation}
\end{otherl}

Previously, Lemma~\ref{nEstim} was proved for the weights $\omega_{a,b}$ (see~\eqref{eqn:Exp}) in~\cite{cons} when $p=a=1$ and in~\cite{Hi-Jor} when $p\ge 1$ and $a>0$. The general case was proved in~\cite{Hi} using the following upper bound for $K_z$ far away from the diagonal, 
\begin{equation}\label{eqn:EstimKer 1}
	|K_{z}(\zeta)|\le C_M \,\,\frac{\omega(z)^{-1/2}}{\tau(z)} \frac{\omega(\zeta)^{-1/2}}{\tau(\zeta)}\left(\frac{\min\left(\tau(z),\tau(\zeta)\right)}{|z-\zeta|}\right)^M, \quad  z,\zeta\in \D, \  z\ne \zeta,
\end{equation}
where $M>0$ is an arbitrary constant.
The estimate~\eqref{eqn:EstimKer 1} was obtained in~\cite{xiaof} for a large class of  (not necessarily radial) weights containing $\mathcal{W}$.

The next lemma concerns the normalized kernel \eqref{def:k} and follows directly from Theorem \ref{RK-PE}.

\begin{lem}\label{lem:RK-PE1}
Let $n$ be a non-negative integer and $\omega\in\mathcal{W}$. 
\begin{enumerate}
\item[(a)] For $0< p\le \infty$ and  $0< q < \infty,$
\begin{equation}\label{eqn:Eq-NE1}
|k^{(n)}_{p,z}(\zeta)|^q   \asymp \tau(z)^{2(1-q/p)}|k^{(n)}_{q,z}(\zeta)|^q,\qquad z, \zeta\in \D.
\end{equation}
\item[(b)] For $0<p<\infty$ and $q=\infty,$ 
$$
	|k^{(n)}_{p,z}(\zeta)|  \asymp \tau(z)^{-2/p}|k^{(n)}_{q,z}(\zeta)|,\qquad z, \zeta\in \D.
$$
\end{enumerate}
\end{lem}

\begin{lem}\label{lem:scales}
Let $\omega\in\mathcal W$. As $r\to1$,
\begin{equation}\label{eq:scale-small}
\tau(r)=o(1-r),\qquad \varphi'(r)\tau(r)\longrightarrow\infty,
\qquad R(r)=o(\tau(r)).
\end{equation}
For every fixed $h>0$, $\varphi'(s)/\varphi'(r)\to1$ uniformly for
$|s-r|\le h\tau(r)$. In particular, for all sufficiently small $\delta>0$,
\begin{equation}\label{eq:scale-local}
R(\zeta)\asymp R(z),\qquad z\in\D,\quad \zeta\in D_\delta(z).
\end{equation}
Moreover, $\varphi'(r)\psi_\omega(r)\to1/2$ as $r\to1$.
\end{lem}

\begin{proof}
Radiality and $\varphi\in C^2(\D)$ give $\varphi'(0)=0$ and
$$
r\varphi'(r)=\int_0^r t\Delta\varphi(t)\,dt.
$$
Thus $\varphi'(r)>0$ for $r>0$, and $r\varphi'(r)$ is increasing.

Put $\eta(s)=\sup_{s\le t<1}|\tau'(t)|$. Since $\eta(s)\to0$,
$$
\tau(r)=-\int_r^1\tau'(t)\,dt\le(1-r)\eta(r)=o(1-r).
$$
Fix $r_0>1/2$ and write $\eta_0=\eta(r_0)>0$.
For $r$ sufficiently close to $1$, the interval
$[r-\tau(r)/\eta_0,r]$ lies in $[r_0,1)$, and $\tau(t)\le2\tau(r)$ there.
Using $\Delta\varphi\ge c\tau^{-2}$, with $c>0$ independent of $r_0$, we obtain
$$
\varphi'(r)\ge\frac1r\int_{r-\tau(r)/\eta_0}^{r}
t\Delta\varphi(t)\,dt\ge\frac{c}{8\eta_0\tau(r)}.
$$
Letting first $r\to1$ and then $r_0\to1$ proves
$\varphi'(r)\tau(r)\to\infty$, and hence $R=o(\tau)$.

For $I_r=[r-h\tau(r),r+h\tau(r)]$, the first assertion gives
$I_r\subset(0,1)$ near the boundary. The condition $\tau'\to0$ implies
$\tau(t)/\tau(r)\to1$ uniformly on $I_r$. With $y(t)=t\varphi'(t)$, it follows that
$$
\sup_{s\in I_r}|y(s)-y(r)|
\le\int_{I_r}t\Delta\varphi(t)\,dt\lesssim\tau(r)^{-1}
=o(\varphi'(r)).
$$
Since $s/r\to1$ uniformly on $I_r$, this proves the asserted flatness of
$\varphi'$. It implies \eqref{eq:scale-local} near the boundary; on compact
subsets the same comparison follows from the positivity and continuity of $R$.

Finally, put $a_r=\varphi'(r)$. Then $a_r(1-r)\to\infty$, and
$$
a_r\psi_\omega(r)=\int_0^{a_r(1-r)}
\exp\left(-2\left[\varphi\left(r+\frac{x}{a_r}\right)-\varphi(r)\right]\right)\,dx.
$$
For fixed $x\ge0$, flatness and $a_r^{-1}=o(\tau(r))$ give
$\varphi(r+x/a_r)-\varphi(r)\to x$.
Monotonicity of $s\varphi'(s)$ gives
$\varphi(r+x/a_r)-\varphi(r)\ge rx$ on the interval of integration.
After extending the integrand by zero, it is bounded by $e^{-x}$ for
$r\ge1/2$. Dominated convergence therefore gives the limit
$\int_0^\infty e^{-2x}\,dx=1/2$.
\end{proof}

Consequently, there are constants $\gamma>0$ and $r_*<1$ such that, for
all sufficiently small $\delta>0$ and $|z|\ge r_*$,
\begin{equation}
\frac1{\gamma R(z)} \leq \inf_{\zeta \in D_\delta(z)} \varphi'(\zeta)
\leq \sup_{\zeta \in D_\delta(z)}\varphi'(\zeta) \leq \frac\gamma{R(z)}.
\label{JT09}
\end{equation}

The following result can be found in \cite[Lemma 2.2]{PP1}). (Among other things, it  implies the boundedness
of the point evaluation functionals in $A^2_{\omega}$ at all $z\in\D$.)

\begin{otherl}\label{lem:subHarmP}
Let $\omega \in \mathcal W$ and $0<p<\infty$. If $\beta \in \mathbb{R},$ there exist $M \geq 1$ and $d_1 >0$ such that
\begin{equation}
|f(z)|^p \omega(z)^{\beta} 
\leq  
\frac{M}{\delta^2\tau(z)^2}\int_{D_\delta(z)}{|f(\zeta)|^p \omega(\zeta)^{\beta} \   dA(\zeta)},\quad z\in\D,
\label{JT09a}
\end{equation}
for all $f \in H(\mathbb{D})$ and $0<\delta< d_1$.
\end{otherl}
We next observe similar estimates\footnote{In the case $n=1$,
the upper bound in \eqref{lem:subHarmP1} is larger than that in  Lemma 3.3(b) of \cite{xiaof}. However, in our
opinion the proof in \cite{xiaof} only works for the expression $\nabla (|f| e^{- \varphi} ) $, but not
for $|f'| e^{- \varphi}$, contrary to what is claimed in the citation.}   
for the derivatives $f^{(n)}$ of $f$.

\begin{lem}\label{lem:subHarmP2}
Assume $\omega \in \mathcal W$ and let $0<p<\infty$, $\delta> 0$ and $n \in \mathbb{N}_0$.  There 
are positive constants  $M_{n,\delta}$ such that
\begin{equation}\label{lem:subHarmP1}
    |f^{(n)}(z)|^p\omega(z)^{p/2}
    \leq \frac{M_{n,\delta}}{\tau(z)^2R(z)^{pn}}
    \int_{D_\delta(z)}|f(\zeta)|^p\omega(\zeta)^{p/2}\,dA(\zeta),\quad z\in\D,
\end{equation}
for all $ f \in H(\mathbb{D})$.
\end{lem}

\begin{proof} Due to the positivity of the integrand, it suffices to prove the result for sufficiently small $\delta > 0$ only. 
We proceed by induction. Lemma~\ref{lem:subHarmP} implies the result for $n=0$; we choose $M_{0,\delta} = M\delta^{-2}$
with $M$ as in Lemma \ref{lem:subHarmP}. Let us next prove the case $n=1$. 
Let $ f \in H(\mathbb{D})$. 
We have
\begin{equation*}
\big|\nabla (|f| e^{- \varphi} ) \big| = 
\big|  ( \nabla |f|  - |f| \nabla \varphi) e^{- \varphi} \big|
\end{equation*}
at points where $f\ne0$. Since $|\nabla|f||=|f'|$ there, by the triangle inequality, 
\begin{equation}
|f' | e^{- \varphi} \leq \big|\nabla (|f| e^{- \varphi} ) \big| + |f| \, |\nabla  \varphi| e^{- \varphi} .
\label{JT42}
\end{equation}
The weighted gradient estimate in \cite[Lemma~2.2]{Hi} (cf. \cite[Lemma~19(b)]{MMO} and the proof of \cite[Lemma~3.3(B)]{xiaof}) gives, for every sufficiently small $\delta>0$,
\begin{equation}
\begin{split}
& \big|\nabla (|f(z)| e^{- \varphi(z) } ) \big| \leq \frac{C_\delta}{|D_\delta(z)|^{1/p+ 1/2}}
\bigg( \int_{D_\delta(z)} |f|^p e^{- p \varphi } d A \bigg)^{1/p} 
\\
\leq &\frac{C_\delta'}{\tau(z)^{2/p+1}}
\bigg( \int_{D_\delta(z)} |f|^p e^{- p \varphi } d A \bigg)^{1/p} 
\end{split}
\label{JT44}
\end{equation}
where the gradient is understood almost everywhere. We use Lemma~\ref{lem:subHarmP}, radiality, and $\varphi'\le R^{-1}$ to estimate the second term in \eqref{JT42}:
\begin{equation}
\begin{split}
& |f(z)| \, | \nabla \varphi(z)| e^{- \varphi(z) } =   |f(z)| \, | \varphi'(|z|)| e^{- \varphi(z) } 
\\ 
\leq &
\frac{C_\delta}{|D_\delta(z)|^{1/p}} \frac1{R(z)} 
\bigg( \int_{D_\delta(z)}  |f(\zeta)|^p e^{- p \varphi(\zeta) } 
d A (\zeta) \bigg)^{1/p}
\\
\leq & 
\frac{ C_\delta' }{\tau(z)^{2/p } R(z)} 
\bigg( \int_{D_\delta(z)} |f(\zeta)|^p e^{- p \varphi(\zeta) } 
d A (\zeta) \bigg)^{1/p} .
\end{split}
\label{JT46}
\end{equation}
The claim of the lemma for $n=1$ follows by combining \eqref{JT42}--\eqref{JT46} and choosing $M_{1,\delta}$ to be
the largest of the constants $C_\delta'$ appearing above, since the estimate
in \eqref{JT44} is not larger than in \eqref{JT46}, since $R\lesssim\tau$ by Lemma~\ref{lem:scales} and compactness. The resulting estimate extends to zeros of $f$ by continuity.

Now, we assume that \eqref{lem:subHarmP1} is true when $n \leq k$ for some $k \in \mathbb{N}$ and show that it holds for $n=k+1.$ By the assumption, \eqref{eqn:asymptau} and \eqref{eq:scale-local}, we have for a sufficiently small $\varepsilon>0$ with $3\varepsilon<\delta$ 
\begin{equation}
\begin{split}
& |f^{(k+1)}(z)|^p \omega(z)^{p/2} \leq  \frac{M_{1,{\varepsilon}}}{\tau(z)^{2} R(z)^{p}}
\int_{D_{{\varepsilon}}(z)} |f^{(k)}(\zeta)|^p \omega(\zeta)^{p/2} \   dA(\zeta)
\\
\lesssim & \frac{1}{\tau(z)^{2} R(z)^{p} }
\int_{D_{{\varepsilon}}(z)} \left( \frac{1}{\tau(\zeta)^{2} R(\zeta)^{pk} }
\int_{D_{{\varepsilon}}(\zeta)} |f(\nu)|^p  \omega(\nu)^{p/2} \   dA(\nu)\right) dA(\zeta)
\\
\lesssim & \frac{1}{\tau(z)^{4} R(z)^{p(k+1)} }
\left( \int_{ {D_{3\varepsilon}(z)} } |f(\nu)|^p  \omega(\nu)^{p/2} \   dA(\nu) \right)
\int_{D_{{\varepsilon}}(z)} dA(\zeta)
\\
\lesssim & \frac{1}{\tau(z)^{2} R(z)^{p(k+1)}} \left(\int_{{D_{3\varepsilon}(z)}} |f(\nu)|^p  \omega(\nu)^{p/2} \   
dA(\nu) \right).
\end{split}
\end{equation}
Since $D_{3\varepsilon}(z)\subset D_\delta(z)$, this completes the proof.
\end{proof}

\section{Proof of the kernel estimate Theorem \ref{nsl}}  \label{sec3}

We are now prepared to prove the first main theorem. The upper estimate in \eqref{e:th1.1} follows easily
from the considerations in the previous section, but the lower estimate requires a longer, different type of 
an argument. Proceeding by induction with respect to $n$, the induction step is divided in two parts.
Using the induction assumption, we first show that, given any point $\zeta$  in any disc  $D_{\delta'}(z)$ with 
a suitable  $\delta'$,  there are  points $\zeta_1$, which are at most at a distance $\sim R(z)$ from $\zeta$ and 
where the lower estimate holds. Then, we show that the lower estimate actually holds in a $\delta''\tau(z)$-
neighborhood of  $\zeta_1$, for another suitable $\delta''$. Combining these 
statements yields the lower bound, since  $R(z) / \tau(z) \to 0$ as $|z| \to 1$.

\begin{proof}[Proof of Theorem \ref{nsl}]
The upper bound in \eqref{e:th1.1} follows by applying Lemma \ref{lem:subHarmP2} to the analytic 
function $\zeta \mapsto k_{p,z}(\zeta)$, where $z \in \D$ is arbitrary. Using the lemma, we find that 
$|k_{p,z}^{(n)}(\zeta)|\omega(\zeta)^{1/2}$ has, for any $\delta > 0$ and  all $\zeta \in \D$, the upper bound 
$$
M_{n,\delta} \tau(\zeta)^{-2/p} R(\zeta)^{-n} \Vert  k_{p,z} \Vert_{A_\omega^p} = 
M_{n,\delta} V_{n,p}(\zeta) \Vert  k_{p,z}\Vert_{A_\omega^p}
= M_{n,\delta} V_{n,p}(\zeta),
$$ 
since $V_{n,p}(\zeta)= \tau(\zeta)^{- 2/p} R(\zeta)^{-n }$  by \eqref{def:V}.
If $\delta \in (0,m_\tau)$ and $z \in \D$, 
then we apply  \eqref{eqn:asymptau} and \eqref{eq:scale-local} to estimate 
$V_{n,p}(\zeta) \leq C_\delta  V_{n,p} (z) $  for $\zeta \in D_\delta(z)$, which yields \eqref{e:th1.1}, once 
$\delta(n) < m_\tau$.

As for the lower estimate in \eqref{e:th1.1}, we proceed by an induction argument with respect to 
$n$. By  Lemma 2.4 of \cite{Hi},  the statement  is true for $n=0$, for some 
$\delta (0)\in (0, m_\tau)$. Let us  fix $n \in \mathbb{N}$ for the rest of the proof and assume that the lower estimate 
in  \eqref{e:th1.1} is true for $n-1$ when $|z|\ge r_{n-1}$, with some $\delta(n-1) \in (0, m_\tau)$ and $C_{n-1}$. 
We may and do assume that both $\delta$ and $\delta(n-1)$ are smaller than $\min(d,d_1,m_\tau)/8$ so that \eqref{RK-Diag}, \eqref{JT09a} and \eqref{lem:subHarmP1} hold, in addition to \eqref{JT09}. 
The proof for the induction step is divided into two parts: we will prove the following two statements.
Throughout the induction step we take $|z|\ge R_n$, where the radius $R_n\in[r_{n-1},1)$
may be increased as needed. By the local flatness in Lemma~\ref{lem:scales}, we may assume that
$R(\zeta)/R(z)\in[1/2,2]$ for $\zeta\in D_{2\delta(n-1)}(z)$, and that all radii
$|\zeta|$ occurring below lie in the range where \eqref{JT09} applies.

\medskip

\noindent
I. There exist constants $\varrho = \varrho(n) >0$ and $\alpha= \alpha(n)>0$ 
such that the following holds: if $z \in \mathbb{D}$ with $|z|\ge R_n$ and $\zeta \in 
D_{\delta(n-1)/2}(z) $, then there exists {$\zeta_1 \in D_{3\delta(n-1)/4}(z)$}  with 
\begin{equation}
|\zeta_1 -\zeta| \leq \alpha R(z)   \ \ \ \mbox{and} \ \ \
\big|k_{p,z}^{(n)}(\zeta_1)\big| \omega(\zeta_1)^{1/2} \geq \varrho V_{n,p}(z) .   \label{JT83}
\end{equation}
\medskip

\noindent
II. Given a constant $\varrho>0$, there exists constants $\beta = \beta(n,\varrho) >0$ and $C_\varrho =C_\varrho(n)> 0$ 
with the following property:
if $z \in \mathbb{D}$ {with $|z|\ge R_n$} and {$\zeta_1 \in D_{3\delta(n-1)/4} (z)$} and  
\begin{equation}
\big| k_{p,z}^{(n)}(\zeta_1)\big| \omega(\zeta_1)^{1/2} \geq \varrho V_{n,p}(z) , \label{JT84}
\end{equation} 
then
\begin{equation}
\big|k_{p,z}^{(n)}(\zeta) \big| \omega(\zeta)^{1/2} \geq C_\varrho V_{n,p}(z) \ \ \ \mbox{for all $\zeta$ with} 
\ |\zeta_1 -\zeta| \leq \beta \tau(z) .  \label{JT86}
\end{equation}

\medskip

\noindent 
Once I and II are shown to hold, one immediately obtains the lower bound in \eqref{e:th1.1} for the index $n$.
Indeed, we take the constants $\varrho$, $\alpha$ from I and then the corresponding $\beta$, $C_\varrho$ from II and, moreover,  
{increase $R_n$ if necessary.} Hence, since
\begin{equation}
{\frac{R(z)}{\beta \tau(z) } \to 0} \ \ \ \mbox{as} \ |z|\to 1. 
\label{JT15a}
\end{equation}
{by \eqref{eq:scale-small}, we may choose $R_n$ so that $\alpha R(z) \leq \beta \tau(z)$ for $|z|\ge R_n$.} 
Now, if $z \in \mathbb{D}$ {with $|z|\ge R_n$} and $\zeta \in D_{\delta(n-1)/2}(z) $, we find $\zeta_1$ such that \eqref{JT83} holds. Accordingly,
\eqref{JT83} yields
\begin{equation}
|\zeta_1 - \zeta| \leq \alpha R(z) \leq \beta \tau(z)
\end{equation}
so that by \eqref{JT86}, the lower bound in \eqref{e:th1.1} holds also at the point $\zeta$. 
Thus, \eqref{e:th1.1} is obtained with the constants $C_n = C_\varrho$ and $\delta(n) = 
\delta(n-1)/2$ {and $r_n=R_n$}.

Proof of the statement I. 
By the induction assumption as regards to  \eqref{e:th1.1},  we have 
for every $z\in \D$ {with $|z|\ge R_n$} and $\zeta \in D_{\delta(n-1)}(z)$
\begin{equation}
C_{n-1} V_{n-1,p}(z)  \omega (\zeta)^{- 1/2} \leq |k_{p,z}^{(n-1)}(\zeta) | 
\leq C_{n-1}' V_{n-1,p}(z) \omega (\zeta )^{- 1/2} .   \label{JT15}
\end{equation}
We fix the constants $C_{n-1}, C_{n-1}'$ for the rest of the proof, and 
choose and fix a constant  $\alpha >0$ large enough such that 
\begin{equation}
{\exp ( - \alpha /(2\gamma) )} < B_n := \frac12\min \{1, C_{n-1}/C_{n-1}' \}, \label{JT15c}
\end{equation}
where $\gamma $ is as in \eqref{JT09}. {Then, we increase $R_n$ so that every $r=|\zeta|$ with $|z|\ge R_n$ and
$\zeta\in D_{\delta(n-1)}(z)$ satisfies} 
\begin{equation}
\alpha R(r) \leq {\frac18} \delta(n-1) \tau(r)  \label{JT10a}
\end{equation} 
and $r-\alpha R(r)>0$; cf. \eqref{JT15a}.

We next  observe that due to \eqref{JT10a}, every point  $\zeta \in (r- \alpha R(r), r)$
belongs to the set $D_{\delta(n-1)}(r)$ and thus the inequality \eqref{JT09} can be 
applied to obtain that  $\varphi'(\zeta) \geq (\gamma R(r) )^{-1}$ for 
all  $\zeta \in (r- \alpha R(r), r)$. Then, the mean value theorem implies
\begin{equation}
\begin{split}
& \varphi(r)- \varphi(r - \alpha R(r) ) = \varphi'(\zeta) \alpha R(r) 
\geq 
\frac\alpha\gamma,
\end{split}
\end{equation}
where $\zeta \in (r- \alpha R(r), r  )$.  Hence, also
\begin{equation}
\frac{\omega(r)^{1/2}}{\omega(r - \alpha R(r) )^{1/2} } = \exp\big( - \varphi(r)
+ \varphi(r - \alpha R(r) )  \big)
\leq \exp ( - \alpha \gamma^{-1} ) 
\label{JT10}
\end{equation}
and applying the same estimate with $\alpha/2$ and using \eqref{JT15c}, we conclude that  
\begin{equation}
\frac{\omega(r)^{1/2} }{\omega(r - \alpha R(r) /2)^{1/2} }  \leq B_n  
 \label{JT17}
\end{equation} 
holds for all radii $r=|\zeta|$ under consideration.

\vskip1cm 

\begin{tikzpicture}
\draw[->,thin] (-3,-3) -- (9,-3);

\node (A) at  (8,-2.6)  {$\ \ {\rm Re}$} ; 
 
\draw[thick](3,1) circle (2.8cm) ;  
\filldraw[fill=lightgray,thick] (3,1) circle (1.4cm) ;  

\node (C) at  (2.8,-1)  {$D_{\delta(n-1)}(z)$} ; 

\draw[densely dotted,thick] (3,0.5) -- (5.8,0.5)  
node[anchor=west] {$D_{\delta(n-1)/2}(z)$};

\draw[thick](3,1) circle (0.03cm);
\draw[thick] (3,0.98) node[anchor=west] {$z$} -- (3,1.02);

\draw[thick](2.5,1.8) circle (0.03cm)
node[anchor=west] {$\zeta = r e^{i\theta}$} ;

\draw[thick](1.4,1.7) circle (0.03cm);

\node (E) at (-0.8,1.7)  {$\big(r - 2^{-1}\alpha R(r)\big) e^{i\theta} = {\zeta_0}$};

\draw[thick] (1.4,1.7) -- (2.5,1.8);
\node (D) at (2,2.1) {$\Gamma(\zeta)$}; 
\end{tikzpicture}

\vskip1cm

We fix now arbitrary  $z \in \D$ with $|z| \geq R_n$ and $\zeta = r e^{i\theta} \in D_{\delta(n-1)/2} (z)$ for the rest of the 
proof; see the figure. Then, 
\begin{equation}
\begin{split}
&\big| z -  e^{i\theta} {\big(r - \alpha R(r)\big)}\big|
\leq | z - \zeta| + \big|\zeta -  e^{i\theta} {\big(r - \alpha R(r)\big)}\big|
\\
\leq & {\frac{\delta(n-1)\tau(z)}{2} +  \alpha R(r) \leq \frac{3\delta(n-1)\tau(z)}{4}}
\end{split}  \label{JT19}
\end{equation}
by \eqref{JT10a}, so that 
\begin{equation}
{\zeta_0} := e^{i \theta} \big( r - \alpha R(r) / 2 \big)  {\in D_{3\delta(n-1)/4} (z)} .
\end{equation} 
Let $\Gamma(\zeta)$ denote the line segment with endpoints ${\zeta_0}$ and $\zeta$.  Our aim is to show
that $\Gamma(\zeta)$ contains points where the lower estimate holds, which proves the statement I.
{The whole segment lies in $D_{3\delta(n-1)/4}(z)$, and its length is
$\alpha R(r)/2\le\alpha R(z)$.}

The inequalities \eqref{JT15}, \eqref{JT17} yield
\begin{equation}
\begin{split}
& |k_{p,z}^{(n-1)}({\zeta_0})| \leq C_{n-1}' V_{n-1,p}(z) \omega ({\zeta_0})^{- 1/2} \\
= & C_{n-1}' V_{n-1,p}(z) \omega (r - \alpha R(r)/2)^{- 1/2} \\
\leq & 
B_n C_{n-1}' V_{n-1,p}(z) \omega (r)^{- 1/2}  = 
B_n C_{n-1}' V_{n-1,p}(z) \omega (\zeta)^{- 1/2} 
\\
\leq & B_n  C_{n-1}'C_{n-1}^{-1} |k_{p,z}^{(n-1)}(\zeta)|  \leq
\frac12 |k_{p,z}^{(n-1)}(\zeta) | 
\end{split}\label{JT11b}
\end{equation}
Now, for the rest of the proof, let the constant $C_n'$ be the same as in the already proved upper bound \eqref{e:th1.1}, and denote
\begin{equation}
c_n = {\frac{C_{n-1}}{16 C_n'}} \ \ \ \mbox{and} \ \ \   D_n := C_{n-1}/(16 \gamma) ,
\label{JT11f}
\end{equation}
where $\gamma$ is as in \eqref{JT09}.
Now,  suppose that 
\begin{equation} 
|k_{p,z}^{(n)}(w)| \leq D_n  V_{n,p} (z) \omega(w)^{-1/2} 
\  \label{JT11}
\end{equation}
for $w$ belonging to a subset $\Lambda(\zeta) \subset \Gamma(\zeta)$  such that
\begin{equation}
{\rm mes}_1 \big( \Gamma(\zeta) \setminus \Lambda(\zeta) \big) \leq c_n R(r) \ , \label{JT11a}
\end{equation}
where ${\rm mes}_1$ denotes the 1-dimensional Lebesgue measure of the given set. 
Then, by \eqref{JT11b},
\begin{equation}
\begin{split}
& \frac12 |k_{p,z}^{(n-1)}(\zeta)| \leq 
|k_{p,z}^{(n-1)}(\zeta) -k_{p,z}^{(n-1)}({\zeta_0})| \leq
\int_{\Gamma(\zeta)} |k_{p,z}^{(n)} (w) | dw\\
=  & \int_{\Lambda(\zeta)} |k_{p,z}^{(n)} (w)| dw
+ \int_{\Gamma(\zeta) \setminus \Lambda(\zeta)} |k_{p,z}^{(n)} (w)| dw. \label{JT11c}
\end{split}
\end{equation}
Using \eqref{JT11}, \eqref{JT09}, \eqref{def:V} 
and \eqref{JT17}, the first integral in \eqref{JT11c} can  be bounded from above by
\begin{equation}
\begin{split}
&  D_n V_{n,p} (z)\int_{{\zeta_0}}^{\zeta}\omega(w)^{-1/2} dw  
= D_n  V_{n,p} (z) \int_{|{\zeta_0}|}^{|\zeta|}
e^{ \varphi(s) } \varphi'(s) \varphi'(s)^{-1}  ds
\\
\leq &  D_n  \gamma  R(z)  V_{n,p} (z) \int_{|{\zeta_0}|}^{|\zeta|} e^{\varphi(s) } \varphi'(s) ds
\\
=  & D_n  \gamma   V_{n-1,p} (z)  \big( e^{\varphi(\zeta)}  - e^{\varphi({\zeta_0})}  \big)
\\
=  &  D_n  \gamma   V_{n-1,p} (z) \big( \omega(r)^{-1/2} - \omega(r- \alpha R(r) /2)^{-1/2}   \big) 
\\
\leq & D_n  \gamma   V_{n-1,p} (z) \omega(r)^{-1/2} {\leq} \frac{C_{n-1}}8   V_{n-1, p} (z) \omega(\zeta)^{-1/2}.  
\end{split}
\label{JT12}
\end{equation}
To estimate the integral over $\Gamma(\zeta) \setminus \Lambda(\zeta)$ in \eqref{JT11c} we use \eqref{JT11a} and 
the already proved upper bound in \eqref{e:th1.1} for $n$:  
\begin{equation}
\begin{split}
& \int_{\Gamma(\zeta) \setminus \Lambda(\zeta)} |k_{p,z}^{(n)} (w)| dw 
\leq  {\rm mes}_1 \big( \Gamma(\zeta) \setminus \Lambda(\zeta) \big)
 \sup\limits_{w \in \Gamma} |k_{p,z}^{(n)} (w)|  
\\
\leq & c_n C_n' R(r) V_{n,p}(z)\sup\limits_{w \in \Gamma} \omega(w)^{-1/2} {\leq} 
{2}c_n C_n' V_{n-1,p}(z)  \omega(\zeta)^{-1/2} 
\\
\leq & \frac{C_{n-1}}8 V_{n-1,p}(z)  \omega(\zeta)^{-1/2}
\end{split} \label{JT18}
\end{equation}

Combining \eqref{JT11c}--\eqref{JT18} we get for $|k_{p,z}^{(n-1)}(\zeta)|$ the upper estimate
$$
2^{-1}C_{n-1} V_{n-1,p}(z)  \omega(\zeta)^{-1/2}. 
$$
This contradicts with the lower estimate \eqref{JT15} in the induction assumption. Thus, by 
the definition of the subset $\Lambda(\zeta)$ we conclude that in every line segment
$\Gamma(\zeta)$ there is a subset $\Omega(\zeta) = \Gamma(\zeta) \setminus \Lambda(\zeta)$ 
with measure at least $ c_n R(r)$, ${c_n = C_{n-1} /(16C_n') >0}$,
where the lower bound in \eqref{JT83} holds with constant 
$\varrho  = D_n = C_{n-1}/(16 \gamma)$. 

\medskip

We next prove the statement II. Let $\varrho > 0$ be given, and let $z$ and $\zeta_1$ be as in the 
assumption of the statement. 
We start by showing that for some constant $C_n > 0$, there holds the estimate 
\begin{equation}
\big| \nabla ( |k_{p,z}^{(n)} (\zeta)| \omega^{1/2} (\zeta)) \big|
\leq 
C_n  \tau(z)^{-2/p - 1 }  R(z)^{-n}, \ \ \ z\in \D, \ \zeta \in {D_{\delta(n-1)}(z)}. \label{JT88}
\end{equation}
Indeed, for any $z\in \D$, applying \eqref{JT44} to the analytic function $\zeta \mapsto k_{p,z}^{(n)}(\zeta)$ and using
then \eqref{lem:subHarmP1} {with local radius $\delta(n-1)/4$} yields, for some constants $C_{1,n},
C_{2,n} > 0$,
{
\begin{equation}
\begin{split}
& \big| \nabla ( |k_{p,z}^{(n)}(\zeta)| \omega(\zeta)^{1/2}) \big|^p
\leq
 \frac{ C_{1,n}}{\tau(z)^{p+2}}
 \int_{D_{\delta(n-1)/4}(\zeta)} |k_{p,z}^{(n)}(\nu)|^p\omega(\nu)^{p/2}\,dA(\nu)
\\
\leq & \frac{C_{2,n}}{\tau(z)^{p+2}}\!\!
 \int_{D_{2\delta(n-1)}(z)}
 \frac{1}{\tau(\nu)^2R(\nu)^{pn}}
 \int_{D_{\delta(n-1)/4}(\nu)}|k_{p,z}(\xi)|^p\omega(\xi)^{p/2}\,dA(\xi)\,dA(\nu).
\end{split}\label{JT89}
\end{equation}}
{Here $\zeta\in D_{\delta(n-1)}(z)$, and
$D_{\delta(n-1)/4}(\zeta)\subset D_{2\delta(n-1)}(z)$ by \eqref{eqn:asymptau}.}
Here, due to {\eqref{eq:scale-local} and \eqref{eqn:asymptau}}, for some constant $C_{3,n} > 0$ we have
\begin{equation}
\frac{1}{C_{3,n}} \tau(z)^2 R(z)^{pn}  \leq  \tau(\zeta)^2 R(\zeta)^{pn}  \leq C_{3,n} \tau(z)^2 R(z)^{pn}
\end{equation}
for all $\zeta \in {D_{2\delta(n-1)} (z)}$. Thus, \eqref{JT89} is bounded by
\begin{equation*}
\begin{split}
& \frac{C_{4,n}}{ \tau(z)^{p + 2}  R(z)^{pn} }
\int_{{D_{3 \delta(n-1)}(z)} }{|k_{p,z}(\nu)|^p \omega(\nu)^{p/2} \   dA(\nu)} 
\\
\leq &  
\frac{C_{4,n}}{ \tau(z)^{p + 2}  R(z)^{pn} }
\int_{\D} |k_{p,z}(\nu)|^p \omega(\nu)^{p/2} \   dA(\nu) = \frac{C_{4,n}}{ \tau(z)^{p + 2}  R(z)^{pn} } ,
\end{split}
\end{equation*}
since $k_{p,z}$ is the kernel  normalized in $A_\omega^p$. This yields \eqref{JT88}. 

{The gradient bound for the locally Lipschitz function $|k_{p,z}^{(n)}|\omega^{1/2}$ gives us,}
with the same constant $C_n$ as in \eqref{JT88},
\begin{equation}
\begin{split}
& 
\big| |k_{p,z}^{(n)} (\zeta)| \omega(\zeta)^{1/2} - |k_{p,z}^{(n)} (\zeta_1)| 
\omega(\zeta_1)^{1/2} \big| {\leq C_n\tau(z)^{-2/p-1}R(z)^{-n}|\zeta-\zeta_1|}  
\\ 
\leq & C_n \beta \tau(z)^{-2/p}  R(z)^{-n} =  C_n  \beta  V_{n, p} (z)
\end{split}  \label{JT92}
\end{equation}
{provided $\beta\le\delta(n-1)/4$ and $|\zeta_1-\zeta|\le\beta\tau(z)$;
the segment from $\zeta_1$ to $\zeta$ is then contained in $D_{\delta(n-1)}(z)$.} 
It is now plain that choosing {$\beta = \min\{\delta(n-1)/4,\varrho/(2C_n)\}$} for the number $\varrho$ of the assumption, the triangle inequality 
together with \eqref{JT84} and \eqref{JT92} yield the bound \eqref{JT86} with {$C_\varrho = C_{\varrho}(n) = \varrho/2$}.
\end{proof}

\begin{rem}  \label{delta}  \rm
Let us note that in the proof we chose $\delta(n) >0$ so that it satisfies
\begin{equation}
\delta(n) < {\min \big\{ \delta(n-1), d/8, d_1/8, m_\tau/8 \big\}}. 
\end{equation} 
See \eqref{def:mm},  \eqref{RK-Diag}  and \eqref{JT09a} for the
choice of these numbers. 
\end{rem}

Let us record the following consequences of Theorem \ref{nsl}.  

\begin{cor}\label{newcor}
If $n \in \mathbb{N}$, $\delta > 0$ is small enough and $z \in \D$ {with $|z|\ge r_n$}, then 
\begin{equation}
|K_z^{(n)}(\zeta)| \asymp  R(\zeta)^{-n} |K_z (\zeta)|, \ \ \ \zeta \in D_\delta(z),   \label{JT93}
\end{equation}
where $R$ is as in \eqref{def:R}.
\end{cor}

\begin{proof}
If $\delta>0$ is smaller than $\delta(n)$  in Theorem \ref{nsl}, we obtain
by \eqref{e:th1.1},  \eqref{def:k}, \eqref{def:V},  
for all $z \in \D$ {with $|z|\ge r_n$} and all $\zeta \in D_\delta(z)$
\begin{equation*}
\begin{split}
& |K_z^{(n)}(\zeta)| =  \Vert K_z \Vert_{A_\omega^p}  |k_{z,p}^{(n)}(\zeta)| 
\asymp \Vert K_z \Vert_{A_\omega^p}  R(z)^{-n} |k_{z,p} (\zeta)| 
\\
\asymp &  \Vert K_z \Vert_{A_\omega^p}  R(\zeta)^{-n} |k_{z,p} (\zeta)|
=   R(\zeta)^{-n} |K_z (\zeta)| .
\end{split}
\end{equation*}
\end{proof}

\begin{cor}\label{NthKestim}
Given  $0<p<\infty$, $\beta\in\R$, $n\in\N$ and $\omega\in {\mathcal W}$, there holds
\begin{equation}\label{Eq-NE1-der}
  \int_{\D} |K^{(n)}_{z}(\zeta)|^p\,\omega(\zeta)^{p/2}\,\tau(\zeta)^{\beta}\,\,R(\zeta)^{np}\,dA(\zeta) \asymp \om(z)^{-p/2}\, \tau(z)^{2(1-p)+\beta}, \ \ {|z|\ge r_n}.
\end{equation}
{The upper estimate holds for all $z\in\D$.}
\end{cor}

\begin{proof} 
By Lemma \ref{lem:subHarmP2}, we have 
$$
	|K_z^{(n)}(\zeta)|^p \omega(\zeta)^{p/2}\tau(\zeta)^\beta \,R(\zeta)^{np}
	\lesssim  \tau(\zeta)^{\beta- 2} 
	\int_{D_\delta(\zeta)}{|K_z(\nu)|^p \omega(\nu)^{p/2} \   dA(\nu)}.
$$
Using this together with Fubini's theorem and \eqref{eqn:asymptau}, we obtain
\begin{displaymath}
\begin{split}
&\int_{\D}|K_z^{(n)}(\zeta)|^p \omega(\zeta)^{p/2}\tau(\zeta)^\beta \,R(\zeta)^{np}\, dA(\zeta) 
\\	
\lesssim & \int_{\D}\left(\tau(\zeta)^{\beta-2} \int_{D_\delta(\zeta)}{|K_z(\nu)|^p \omega(\nu)^{p/2} \   dA(\nu)}\right)dA(\zeta)
\\
\lesssim &\int_{\D}|K_z(\nu)|^p \omega(\nu)^{p/2} \tau(\nu)^{\beta}  dA(\nu).
\end{split}
\end{displaymath}
Thus, the desired upper estimate follows from Lemma \ref{nEstim}. 

The lower estimate {for $|z|\ge r_n$} follows from \eqref{JT93},  \eqref{eqn:asymptau} and Theorem \ref{RK-PE}: 
\begin{equation*}
\begin{split}
&  \int_{\D}|K_z^{(n)}(\zeta)|^p \omega(\zeta)^{p/2}\tau(\zeta)^\beta\,R(\zeta)^{np}\, dA(\zeta) 
\\ 
\geq & 
\int_{D_\delta(z)}|K_z^{(n)}(\zeta)|^p \omega(\zeta)^{p/2}\tau(\zeta)^\beta\,R(\zeta)^{np}\, dA(\zeta)
\\ 
{\gtrsim} & 
\int_{D_\delta(z)}|K_z(\zeta)|^p \omega(\zeta)^{p/2}\tau(\zeta)^\beta \, dA(\zeta)
\\ 
\gtrsim & 
\tau(z)^{\beta} \|K_z\|^p_{A^p_\om}\gtrsim 
\om(z)^{-p/2}\, \tau(z)^{2(1-p)+\beta}.
\end{split}
\end{equation*}
\end{proof}

We close this subsection by considering the polynomial model weights $\omega_\alpha(z)=(1-|z|^2)^\alpha$ under the normalization used in this paper and comparing the resulting growth rates near the boundary with those in Theorem~\ref{nsl} and Corollary~\ref{newcor} even though these weights do not belong to the class $\mathcal{W}$. For  $0 < p < \infty$ and $\alpha > -1$, recall that the standard Bergman space $A^p_\alpha(\D)$ consists of all functions $f$ analytic in $\D$ such that
        \[ \|f\|_{A^p_\alpha}^p = \int_{\D} |f(z)|^p (1 - |z|^2)^\alpha\,dA(z) < \infty. \]
        Fix $\alpha>0$ and put $\omega_\alpha(z)=(1-|z|^2)^\alpha$. With our convention $A^p_{\omega_\alpha}=A^p_{p\alpha/2}$ and in particular $A^2_{\omega_\alpha}=A^2_\alpha$.
        For $p=2$, the classical reproducing kernel and its $n$th derivative with respect to $\zeta$ are given by
$$
	K_z^\alpha(\zeta) = \frac{\alpha+1}{(1 - \bar{z}\zeta)^{2+\alpha}}
$$
and 
$$
	(K^\alpha_z)^{(n)}(\zeta) = {(\alpha+1)}\frac{\Gamma(2+\alpha+n)}{\Gamma(2+\alpha)}  \frac{\bar{z}^n}{(1 - \bar{z}\zeta)^{2+\alpha+n}},
$$
where $\Gamma$ is the Gamma function.
As a direct  consequence,
 \begin{equation}\label{ker2}
     |(K^\alpha_z)^{(n)}(\zeta)|\asymp {|z|^n}(1-|z|^2)^{-n}|K^\alpha_z(\zeta)|, \quad \zeta \in D(z,(1-|z|)/2).
 \end{equation}
Observe that, for every fixed $r_0\in(0,1)$, the factor $|z|^n$ can be absorbed into the comparison constants whenever $|z|>r_0$. Further, if $p(2+\alpha/2)>2$, the standard kernel integral estimate gives
$$
	{\|K^\alpha_z\|_{A^p_{\omega_\alpha}}=\|K^\alpha_z\|_{A^p_{p\alpha/2}}\asymp (1 - |z|^2)^{-\left(2+\frac{\alpha}{2}-\frac{2}{p}\right)}},
$$
and so, for $\zeta \in D(z, (1-|z|)/2)$ and $|z|>r_0$, the normalized reproducing kernel satisfies
$$
	|(k^\alpha_{p,z})^{(n)}(\zeta)|=\frac{|(K^\alpha_z)^{(n)}(\zeta)|}{{\|K^{\alpha}_z\|_{A^p_{\omega_\alpha}}}} {\asymp}(1 - |z|^2)^{-(\frac{2}{p}+n+\frac{\alpha}{2})}.
$$
Thus,
    \begin{equation}\label{ker1}
        |(k^\alpha_{p,z})^{(n)}(\zeta)|(1-|\zeta|^2)^{\alpha/2}\asymp (1-|z|^2)^{-\frac{2}{p}-n}{,\qquad |z|>r_0}.
    \end{equation}
On the other hand, writing $\omega_\alpha=e^{-2\varphi_\alpha}$, we have
$$
\Delta\varphi_\alpha(z)=\frac{2\alpha}{(1-|z|^2)^2}, \quad{\rm where},\ \varphi_\alpha(z)=-\frac{\alpha}{2}\log(1-|z|^2).
$$
Hence,
    $${R_\alpha(z)\asymp \tau_\alpha(z)}\asymp (1-|z|^2), \quad z\in\D.$$
    It follows that \eqref{ker2} and \eqref{ker1} have the same asymptotic growth rates near the boundary as Corollary \ref{newcor} and Theorem \ref{nsl}, respectively.

\section{Preliminaries for the embedding theorems and weighted composition operators}\label{sec4}

We will apply in the next sections Theorem \ref{nsl} to obtain new results on embeddings of large Bergman spaces into weighted  $L^p$-spaces and to generalized weighted composition operators. This section contains a couple of preparatory results on average functions and Berezin transforms which are needed in the  subsequent proofs. 

If a positive measure $\mu$ on $\D$ and $\delta > 0$ are given, we introduce the generalized average function
\begin{equation}
\widehat{\mu_{ \delta}}(z)= \mu(D_{\delta}(z))\cdot\tau(z)^{-2}, \quad z\in \D,  \label{JT105}
\end{equation}	
and the general $(n,t)$-Berezin transform
\begin{equation}
G_{n, t}(\mu)(z) 	= \int_{\D} |k^{(n)}_{t,z}(\zeta)|^t\, \om(\zeta)^{t/2}\, \,R(\zeta)^{nt}\,d\mu(\zeta), 
\quad z\in \D,  \label{JT106}
\end{equation}	
where $t>0$ and $n \in \mathbb{N}_0$. 
Given a measurable function $f$, we define the functions  $\widehat{f_\delta}(z)$ 
and $G_{n, t}(f)$  
by replacing  $d\mu$ by $f dA$ in  \eqref{JT105} and \eqref{JT106}, respectively.

We record an observation for use on compact subsets of the disk. Radiality gives
$$
 K_z^{(n)}(\zeta)=\bar z^{\,n}H_n(\bar z\zeta),\qquad
 H_n(w)=\sum_{j=0}^{\infty}
 \frac{(j+n)!}{j!\,\|\zeta^{j+n}\|_{A^2_\omega}^{2}}w^j,
$$
where $H_n(0)>0$. Choose $a>0$ sufficiently small that
$|H_n(w)|\ge H_n(0)/2$ for $|w|\le2a$. The kernel norm estimates then give,
for every fixed $0<p\le\infty$,
\begin{equation}\label{eq:compact-kernel-test}
 |k_{p,z}^{(n)}(\zeta)|\ge c>0,
 \qquad a\le|z|\le2a,\quad \zeta\in\D.
\end{equation}
The constants may depend on $p,n,a$ and $\omega$. In addition, the angular
mean-value inequality for $|H_n|^q$ gives, for every $q>0$ and every fixed
annulus $E=\{b<|z|<c\}$ with $0<b<c<1$,
\begin{equation}\label{eq:annular-kernel-test}
 \int_E|k_{p,z}^{(n)}(\zeta)|^q\,dA(z)\ge c_E>0,
 \qquad \zeta\in\D.
\end{equation}

The case $n=0$ of the following lemma was proved in \cite[Lemma 3.4]{Hi}. 

\begin{lem}\label{lem:bothtilde1} Let $n$ be a nonnegative integer. For  $1\le p\le\infty$ and  $\alpha \in \mathbb{R}$ and $t>0,$ the mapping $f\longmapsto G_{n,t}(f)$ is a bounded linear operator in $L^p$.
\end{lem}

\begin{proof}
The proof is trivial if $p=\infty.$ Hence, the  claimed boundedness for $1<p<\infty$ follows by interpolation,
once we show that it holds for $p=1$. To this end, we write using
Lemma \ref{lem:subHarmP2}, Fubini's theorem  and  Lemma \ref{nEstim},
\begin{equation*}
\begin{aligned}
&\int_{\D}|k_{t,z}^{(n)}(\zeta)|^t \, dA (z) \\
\lesssim & \frac{\om(\zeta)^{-t/2}}{\tau(\zeta)^{2}
\,R(\zeta)^{nt}}
\int_{\D}\left(\int_{D_\delta(\zeta)}|k_{t,z}(\nu)|^t \omega(\nu)^{t/2}\,dA(\nu)\right)\,dA(z)
\\
\le &
\frac{\om(\zeta)^{-t/2}}{\tau(\zeta)^{2}\,\,R(\zeta)^{nt}}\int_{D_\delta(\zeta)}
\left(\int_{\D}|K_{\nu}(z)|^t \omega(z)^{t/2}\,\frac{dA(z)}{\tau(z)^{2(1-t) }}\right)\om(\nu)^{t/2}\,dA(\nu)
\\ 
\lesssim  &
\om(\zeta)^{-t/2} \,R(\zeta)^{-nt}.
\end{aligned}
\end{equation*}
Now, if $f \in L^1$, we obtain the desired $L^1$-boundedness by combining the previous calculation  with  Fubini's theorem:
\begin{equation*}
\begin{aligned}
&  \|G_{n,t}(f)\|_{L^1}=\int_{\D} \left|G_{n,t}(f)(z)\right|\, dA (z)
\\
\le & 
\int_{\D} |f(\zeta)|\, \om(\zeta)^{t/2} \,R(\zeta)^{nt}\left(\int_{\D}|k^{(n)}_{t,z}(\zeta)|^t\, 
d A(z)\right) dA(\zeta)
\lesssim 
\|f\|_{L^1}.
\end{aligned}
\end{equation*}
\end{proof}

The next result generalizes \cite[Lemma 7.1]{Hi} to all $n \in \mathbb{N}$. We need the following inequality 
from~\cite[Lemma 3.3]{Hi}: given a positive measure $\mu $  and numbers $t,\delta> 0$ and $0 < p < \infty$, there 
exists a positive constant $C = C(p,\delta)$ such that
\begin{equation}\label{e:lem:bothtilde}
	\int_{\D} |f(z)|^p\, \om(z)^{p/2}\,R(z)^{nt}\,d\mu(z)
	\le C \int_{\D}|f(z)|^p\,\om(z)^{p/2}\, \widehat{\mu_{{\delta}}}(z)\,R(z)^{nt}\,\, dA(z),
\end{equation}
for all $f\in H(\D).$ To include the factor $R^{nt}$, apply \cite[Lemma 3.3]{Hi} to the measure $R^{nt}d\mu$ and use the local comparability of $R$ on the disks $D_\delta(z)$.

\begin{lem} \label{lastL} 
Let $\mu$ be a positive measure on $\D$ and $0<p<\infty$. Then, for some (equivalently, any) $t> 0,$ we have $G_{n,t}(\mu)\in L^p$ if and only if $\widehat{\mu_{\delta}}\in L^p$ for all sufficiently small $\delta >0.$ 
\end{lem}

\begin{proof}
Let us first assume that $\widehat{\mu_{\delta}}\in L^p(\D, dA), $ for any $\delta >0$ 
small enough. If  $p \geq 1,$ we apply \eqref{e:lem:bothtilde} to the function 
$f={k_{t,z}^{(n)}}$ with $p=t$ to get
$$
	G_{n,t}(\mu)(z)\lesssim 
	G_{n,t}(\widehat{\mu_{\delta}})(z), \quad z\in \D.
$$ 
Then, Lemma \ref{lem:bothtilde1} yields
\begin{equation*}
\begin{aligned}
	\|G_{n,t}(\mu)\|_{L^p}\lesssim \|G_{n,t}(\widehat{\mu_{\delta}})\|_{L^p}
	 \lesssim \|\widehat{\mu_{\delta}}\|_{L^p}.
\end{aligned}
\end{equation*}
Now, assume that  $0< p<1.$  Let $\{z_n\}_n$  be any $(\delta,\tau)$-lattice.  Using \eqref{e:lem:bothtilde}, $(a)$ of Theorem \ref{RK-PE}, Lemma \ref{lem:Lcoverings} and \eqref{eqn:asymptau}, it follows that, for $z \in \D$, $G_{n,t}(\mu)(z)^p$ can be estimated from above by
\begin{align*}
	 & \om(z)^{tp/2}\tau(z)^{2tp-2p}\left(\int_{\D}|K^{(n)}_z(\zeta)|^t\,\om(\zeta)^{t/2}\,R(\zeta)^{nt}\,\widehat{\mu_{{\delta/2}}}(\zeta)\, dA(\zeta) \right)^p
	\\
	&\lesssim \om(z)^{tp/2}\tau(z)^{2tp-2p}
\\ &\qquad{\times}\left(\sum_{\substack{n = 0}}^{\infty}\int_{D_\delta(z_n)}|K^{(n)}_z(\zeta)|^t\,\om(\zeta)^{t/2}\,R(\zeta)^{nt}\,\widehat{\mu_{{\delta/2}}}(\zeta)\, dA(\zeta) \right)^p
	\\
	&\lesssim \om(z)^{tp/2}\tau(z)^{2tp-2p}
\\ &\qquad{\times}\left(\sum_{\substack{n = 0}}^{\infty}\widehat{\mu_{{2\delta}}}(z_n)\int_{D_\delta(z_n)}|K^{(n)}_z(\zeta)|^t\,\om(\zeta)^{t/2} \,R(\zeta)^{nt}\,dA(\zeta) \right)^p.
\end{align*}
For $0<p<1,$  we have 
\begin{equation}\label{tf1}
\begin{split}
	&G_{n,t}(\mu)(z)^p\\
	&\lesssim \om(z)^{tp/2}\tau(z)^{2tp-2p}
\\ &\qquad{\times}\sum_{\substack{n = 0}}^{\infty}\widehat{\mu_{{2\delta}}}(z_n)^p\left(\int_{D_\delta(z_n)}|K^{(n)}_z(\zeta)|^t\,\om(\zeta)^{t/2}\,\,R(\zeta)^{nt}\, dA(\zeta) \right)^p.
\end{split}
\end{equation}
On the other hand, by Lemmas \ref{lem:subHarmP2}, \ref{lem:subHarmP} and \ref{lem:Lcoverings}  and  again 
\eqref{eqn:asymptau}, we obtain
\begin{equation*}
\begin{split}
&\left(\int_{D_\delta(z_n)}|K^{(n)}_z(\zeta)|^t  \, \om(\zeta)^{t/2} \, \,R(\zeta)^{nt}\,dA(\zeta)\right)^p\\
&\lesssim \left(\int_{D_\delta(z_n)}\left(\frac{1}{\tau(\zeta)^{2}}\int_{D_\delta(\zeta)}|K_z(\nu)|^{tp}\, \om(\nu)^{pt/2}\, dA(\nu)\right)^{1/p}\, dA(\zeta)\right)^p\\
&\lesssim \tau(z_n)^{2p-2}\left(\int_{D_{3\delta}(z_n)}|K_z(\nu)|^{tp}\, \om(\nu)^{pt/2}\, dA(\nu)\right).
\end{split}
\end{equation*}
Plugging this into \eqref{tf1} shows that $G_{n,t}(\mu)(z)^p$ can be estimated from above by
\begin{align*}
&\om(z)^{tp/2}\tau(z)^{2tp-2p}
\\ &\qquad{\times}\sum_{\substack{n = 0}}^{\infty}\widehat{\mu_{{2\delta}}}(z_n)^p\tau(z_n)^{2p-2}\left(\int_{D_{3\delta}(z_n)}|K_z(\nu)|^{tp}\, \om(\nu)^{pt/2}\, dA(\nu)\right).
\end{align*}
It follows from this and Fubini's theorem that 
\begin{equation*}
\begin{aligned}
& \int_{\D}G_{n,t}(\mu)(z)^p\,dA (z)
\\
\lesssim & 
\sum_{\substack{n = 0}}^{\infty}\frac{\widehat{\mu_{{2\delta}}}(z_n)^p}{\tau(z_n)^{2-2p}}\int_{D_{3\delta}(z_n)}\om(\nu)^{pt/2}\left(\int_{\D}|K_\nu (z)|^{tp}\frac{\om(z)^{tp/2}}{\tau(z)^{2p(1-t)}}\, dA (z)\right)\, dA(\nu).
\end{aligned}
\end{equation*}
Furthermore, \eqref{Eq-NE1} gives us
$$
\int_{\D}|K_\nu(z)|^{tp}\om(z)^{tp/2}\tau(z)^{2p(t-1)}\, 
dA(z)\lesssim \tau(\nu)^{2-2p}\, \om(\nu)^{-tp/2}.
$$
Combining this with \eqref{eqn:asymptau} and Lemma \ref{lem:Lcoverings}, we obtain 
\begin{equation*}
\begin{aligned}
\int_{\D}G_{n,t}(\mu)(z)^p\,dA (z) &\lesssim 
\sum_{n = 0}^{\infty}\widehat{\mu_{{2\delta}}}(z_n)^p\tau(z_n)^{2}
&\lesssim \int_{\D}\widehat{\mu_{{6\delta}}}(z)^p\, dA (z).
\end{aligned}
\end{equation*}

For the converse, Theorem~\ref{nsl} gives
$\widehat{\mu_\delta}(z)\lesssim G_{n,t}(\mu)(z)$ for $|z|\ge r_n$.
On the annulus in \eqref{eq:compact-kernel-test},
$$
 G_{n,t}(\mu)(z)\ge c\int_\D\omega(\zeta)^{t/2}R(\zeta)^{nt}\,d\mu(\zeta).
$$
Consequently, on every compact subdisk $K$, positivity and continuity of
$\omega^{t/2}R^{nt}$ imply
$\mu(K)\lesssim_K\|G_{n,t}(\mu)\|_{L^p}$.
The disks $D_\delta(z)$ with $|z|\le r_n$ lie in one compact subdisk,
so their average functions have $L^p$-norm bounded by the same quantity.
This proves the converse, including the corresponding norm inequality.
\end{proof}

We will also need the following result about  the  atomic decomposition on $A^p_\om$; see~\cite{Hi} for the proof.

\begin{otherp}\label{At1-pp}
Let  $\omega \in \mathcal{W},\, \, 0 < p < \infty $ and  $\{z_j\}_{j =1}^\infty
\subset\D$ be the sequence  defined 
in Lemma \ref{lem:Lcoverings}. The function given by
$$ 
F(z): = \sum_{j = 0}^{\infty} \lambda_j \, k_{p,z_j}(z)
$$ 
belongs to $A^p_\om$ for every sequence $\lambda=\lbrace\lambda_j
\rbrace_{j=1}^\infty \in \ell^{p}$. Moreover,
there holds $ \|F\|_{A^p_\om}\lesssim \|\lambda \|_{\ell^p}. $
\end{otherp}

\section{Embedding theorems}\label{embedding}

In this section we establish embedding theorems of $A^p_\omega$ into $L^q_{\mu(n)}$ for 
a large class of positive measures $\mu$ on $\D$, when $0<p,q<\infty$, $\omega\in {\mathcal W}$
and $L_{\mu(n)}^q$ stands for the space $L^q(\D, \omega^{q/2}R^{nq} d\mu)$. 
Certain special cases of the embeddings of Theorem \ref{thm:diff1} can be formulated as
Littlewood-Paley-type inequalities, see Remark \ref{rem5.2}. 
All positive Borel measures in this section are assumed
to be locally finite. The averaging criteria are independent of the choice
of sufficiently small fixed radius: for $0<s\le\infty$, the corresponding
$L^s$ norms are comparable by a finite-covering argument and
\eqref{eqn:asymptau}.

In the formulation of the next theorems,  the constants $\delta(n)$ are as in Theorem \ref{nsl}, see also Remark \ref{delta}.  We start with the case $q \geq p .$

\begin{thm}\label{thm:diff1}
Let $0< p\le q<\infty$, $n\in \mathbb{N}_0$, $\omega\in{\mathcal W}$, $\delta \in (0, \delta(n))$
and let $\mu$ be a positive Borel measure. 

\smallskip

\noindent {\rm (i)}
The operator $ D^n : A^p_{\omega} \rightarrow L^q_{\mu(n)} $ is bounded if and only if 
 \begin{equation}\label{ldiff1}
\sup_{z\in\D}\frac{\mu(D_\delta(z))}{ \tau(z)^{2q/p} }
<\infty.
\end{equation}

\smallskip

\noindent {\rm (ii)}  The  operator $ D^n : A^p_{\omega} \rightarrow L^q_{\mu(n)} $ is compact if and only if 
\begin{equation}\label{ldiff2}
\lim_{|z|\rightarrow1^-} \frac{\mu(D_\delta(z))}{\tau(z)^{2q/p } } = 0.
\end{equation}
\end{thm}

We emphasize that conditions \eqref{ldiff1} and \eqref{ldiff2} are independent of $n$.

\begin{proof}
(i) First assume that $D^n$ is bounded from $A^p_\omega$ into $L^q_{\mu(n)}$ with $0<p\le q <\infty$. 
For some constant $C>0$, we get using Theorem \ref{nsl} and \eqref{def:R}, \eqref{eqn:asymptau},
\begin{displaymath}
\begin{split}
C  = C \|k_{p,z}\|^q_{A^p_\omega}&\geq  \|k^{(n)}_{p,z}\|^q_{L^q_{\mu(n)}} = \int_{\D}|k^{(n)}_{p,z}(\zeta)|^q\,\omega(\zeta)^{q/2} \,R(\zeta)^{nq}\,d\mu(\zeta)\\
&\geq \int_{D_\delta(z)}|k^{(n)}_{p,z}(\zeta)|^q\,\omega(\zeta)^{q/2} \, R(\zeta)^{nq}\,d\mu(\zeta)
\\
&\geq C'\int_{D_\delta(z)}|k^{(n)}_{p,z}(\zeta)|^q\,\omega(\zeta)^{q/2} \, R(z)^{nq}\,d\mu(\zeta)
\\
&\geq 
C'' \mu \big( D_\delta(z) \big) \tau(z)^{- 2q/p},
\end{split}
\end{displaymath}
for $|z|\ge r_n$. On the remaining compact set, test boundedness
with $P_n(w)=w^n/n!$, whose $n$th derivative is $1$. Since
$\omega^{q/2}R^{nq}$ has a positive minimum on compact subdisks, this bounds
$\mu(D_\delta(z))$ uniformly for $|z|\le r_n$, with a bound proportional to
$\|D^n\|^q$. Thus \eqref{ldiff1} holds on the whole disk.

Conversely, assume that \eqref{ldiff1} holds. By Lemma \ref{lem:subHarmP2}, we obtain
\begin{equation*}
\begin{split}
	\|f^{(n)}\|^q_{L^q_{\mu(n)}}&=\int_{\D}|f^{(n)}(z)|^q\,\omega(z)^{q/2} \, \,R(z)^{nq}\,d\mu(z)
	\\
	&=\int_{\D}\left(|f^{(n)}(z)|^p\,\omega(z)^{p/2}\,R(z)^{np}\,\right)^{q/p} \,d\mu(z)
	\\
	&\lesssim \int_{\D}\left(\frac{1}{\tau(z)^{2}}\int_{D_{\delta/2}(z)}|f(\zeta)|^p\,\omega(\zeta)^{p/2}\,dA(\zeta)\right)^{q/p} \,d\mu(z)
	\\
	&=\int_{\D} \frac{1}{\tau(z)^{{2q/p}} }\left(\int_{\D}|f(\zeta)|^p\,\omega(\zeta)^{p/2}\, \chi_z(\zeta) \, 
	dA(\zeta)\right)^{q/p} \,d\mu(z),
\end{split}  
\end{equation*}
where $\chi_z$ is the characteristic function of the set $D_{\delta/2}(z).$ We get
\begin{equation*}
\begin{split}
\|f^{(n)}\|^p_{L^q_{\mu(n)}} &\lesssim
\left(\int_{\D}\left(\int_{\D}
|f(\zeta)|^p\,\omega(\zeta)^{p/2}\,\chi_z (\zeta) \,dA(\zeta)
\right)^{q/p} \,\frac{d\mu(z)}{\tau(z)^{2q/p } }  \right)^{p/q}.
\end{split}  
\end{equation*}
  By using \eqref{eqn:asymptau} and  applying the well-known continuous version of the Minkowski inequality (often called the integral form of Minkowski's inequality), see Theorem 1.4 in \cite{LLS}, we get
\begin{equation}
\begin{split}
\|f^{(n)}\|^p_{L^q_{\mu(n)}} 
&\lesssim \int_{\D}|f(\zeta)|^p\,\omega(\zeta)^{p/2}\left(\int_{\D}\, \chi_z(\zeta) \,
\frac{d\mu(z)}{\tau(z)^{2q/p} }  \right)^{p/q}dA(\zeta)
\\
&\lesssim 
\int_{\D}|f(\zeta)|^p\,\omega(\zeta)^{p/2}\left(\frac{\mu(D_\delta(\zeta))}{\tau(\zeta)^{2q/p} }  
\right)^{p/q}dA(\zeta)
\\
&\lesssim \left(\sup\limits_{\zeta\in\D}
\frac{\mu(D_\delta(\zeta))}{\tau(\zeta)^{2q/p } } \right)^{p/q} 
\int_{\D}|f(\zeta)|^p\,\omega(\zeta)^{p/2}\,dA(\zeta).
\end{split}  \label{JT54}
\end{equation}

(ii)   We assume that  $D^n$ is a compact operator from $A^p_\omega$ into $L^q_{\mu(n)}$ and prove that \eqref{ldiff2} holds. By Theorem \ref{nsl}, 
\begin{equation*}
\begin{split}
\frac{\mu(D_\delta(z))}{\tau(z)^{2q/p }}
&\lesssim \int_{D_\delta(z)}|k^{(n)}_{p,z}(\zeta)|^q\,\omega(\zeta)^{q/2} \,\,R(\zeta)^{nq}\,d\mu(\zeta) \le \|D^nk_{p,z}\|^q_{L^q_{\mu(n)}} .
\end{split}  
\end{equation*}
By our assumption, using the fact that $k_{p,z}$ converges to zero uniformly on compact subsets of $\D$ as 
$|z| \to 1^-$ (see \cite[Lemma 2.5]{Hi}), we get 
$$
\lim\limits_{|z|\rightarrow1^-} \frac{\mu(D_\delta(z))}{\tau(z)^{2q/p} } = 0.
$$

Conversely, we assume that  \eqref{ldiff2} holds for a given  $\delta \in (0, \delta(n)) $ and prove that the  operator 
$ D^n: A^p_{\omega} \rightarrow L^q_{\mu(n)} $ is compact. Let $\{f_m\}_{m=1}^\infty \subset  A^p_\omega$  be a bounded 
sequence converging to zero uniformly on compact subsets  of $\D$,
and let $\{z_j\}_{j=1}^\infty$ be a $(\delta,\tau)$-lattice given by Lemma \ref{lem:Lcoverings}. To show the compactness, it suffices to
prove that $\|f^{(n)}_m\|_{L^q_{\mu(n)}}\rightarrow 0.$  Given $\varepsilon>0$, we fix $0<r_1<1$ with 
\begin{equation}\label{cdiff1}
 \frac{\mu(D_\delta(z))}{\tau(z)^{2q/p }} <\varepsilon \quad \text{for} \  r_1<|z|<1.
\end{equation}
Observe that one can pick a number $r_1<r_2<1 $ such that if a point $z_j$ of the sequence belongs to 
the set $\{|z|\le r_1\},$ then $D_\delta(z_j)\subset \{|z|\le r_2\}.$ Therefore, since $ \{f_m\}$ converges to zero uniformly on compact subsets of $\D,$  there exists  $m_0 \in \mathbb{N}$ such that, for $z\in\{|z|\le r_2\}$, we have
\begin{equation}\label{cdiff2}
|f_m(\xi)|<\varepsilon \ \ \  \textrm{for } \xi\in \overline{D_\delta(z)} \ \textrm{and} \ m\ge m_0.
\end{equation}
Now,  by \eqref{cdiff2}, Lemma \ref{lem:subHarmP2} and the continuity of  $\tau$ and $\omega$ on $\D$, it is easy to see that 
\begin{equation}\label{cdiff3}
\int_{\{|z|\le r_2\}}|f^{(n)}_m(z)|^q\,\omega(z)^{q/2} R(z)^{nq}\,d\mu(z) <  C\varepsilon^q.
\end{equation}
On the other hand,  by  Lemmas \ref{lem:Lcoverings} and \ref{lem:subHarmP2}, we obtain
\begin{displaymath}
\begin{split}
&\int_{ \{|z|>r_2\}}|f^{(n)}_m(z)|^q\, \omega(z)^{q/2}\,R(z)^{nq}\,d\mu(z) 
\\
\le & \sum_{|z_j|>r_1}\int_{ D_\delta(z_j)}|f^{(n)}_m(z)|^q\,\omega(z)^{q/2} \,R(z)^{nq}\,d\mu(z)
\\
\lesssim & \sum_{|z_j|>r_1}\int_{ D_\delta(z_j)}\frac{1}{\tau(z)^{2q/p }}\left(\int_{D_\delta(z)}|f_m(\zeta)|^p\,\omega(\zeta)^{p/2}\,dA(\zeta)\right)^{q/p}\,d\mu(z).
\end{split}
\end{displaymath}
Therefore, applying  \eqref{eqn:asymptau}, \eqref{cdiff1} and Lemma \ref{lem:Lcoverings} and taking into account  
$q/p\ge 1$, we get 
\begin{displaymath}
\begin{split}
& \int_{ \{|z|>r_2\}}|f^{(n)}_m(z)|^q\, \omega(z)^{q/2} \,R(z)^{nq}\,d\mu(z) 
\\
\lesssim & \sum_{|z_j|>r_1}\left(\int_{D_{3\delta}(z_j)}|f_m(\zeta)|^p\,\omega(\zeta)^{p/2}\,dA(\zeta)\right)^{q/p}
\frac{\mu( D_\delta(z_j))}{\tau(z_j)^{2q/p }}
\\
\lesssim & \varepsilon \|f_m\|^q_{A^p_\omega}.
\end{split}
\end{displaymath}
Combining this with \eqref{cdiff3} yields the desired result.
\end{proof}

\begin{rem} \label{rem5.2}
In Theorem \ref{thm:diff1}, let us take $p=q$ and let $d\mu$ be 
the unweighted Lebesgue  area measure on $\D$. Then, condition \eqref{ldiff1} 
is satisfied, since the radius of the disc $D_\delta(z)$ equals $\delta \tau(z)$, see \eqref{11}, and the theorem implies that for any  $n \in \N$ there is a constant
$C = C_{p,n,\omega}> 0$ such that
\begin{equation}
\int_\D |f^{(n)}|^p R^{np} \omega^{p/2} dA  \leq C \Vert f \Vert_{A_\omega^p}^p 
\end{equation}
for all $f \in A_\omega^p$. Note that the corresponding (two-sided) Littlewood-Paley-formula, where the distortion function $\psi_\omega$ replaces the function $R$ and 
$n=1$, has been proven in Theorem 1.1 of \cite{PaPe}; see also the remarks below 
the definition of $R$ in \eqref{def:R}.
\end{rem}

Let us next consider the case $p > q$. The notation is as in Theorem \ref{thm:diff1}.

\begin{thm}\label{thm:diff2}
Let $0<q < p<\infty$, $n\in \mathbb{N}_0$, $\omega\in{\mathcal W}$, $\delta \in (0, \delta(n))$ and  and let $\mu$ be a positive Borel measure.
Then, the following conditions are equivalent:

\smallskip

\noindent {\rm (i)}  The  operator $ D^n : A^p_{\omega} \rightarrow L^q_{\mu(n)} $ is bounded.

\smallskip

\noindent {\rm (ii)} The  operator $ D^n : A^p_{\omega} \rightarrow L^q_{\mu(n)} $ is compact.

\smallskip

\noindent {\rm (iii)} The average function satisfies $ 	\widehat{\mu_{\delta}} \in L^{\frac{p}{p-q}}. $
\end{thm}

\begin{proof}
 The implication (ii) $\Rightarrow$ (i) is obvious. Next, we prove that (i) is equivalent to (iii). First  we assume that  the operator  $ D^n : A^p_{\omega} \rightarrow L^q_{\mu(n)} $ is bounded. 
For an arbitrary sequence $ \lambda =\lbrace \lambda_j\rbrace_{j=1}^{\infty} \in \ell^p,$  we consider the function 
$$
f_t(z) = \sum_{\substack{j=1}}^{\infty}\lambda_j \  r_j(t) \,k_{p,z_j}(z) \ ,  \ \   \   \      0 < t < 1,
$$
where $ r_j: (0,1) \to [-1,1]$ is the $j$th Rademacher function (see \cite{Lue1} or Appendix A of \cite{duren}) and $\{z_j\}_{j=1}^\infty$ enumerates the points with
$|z_j|\ge r_n$ in the lattice of Lemma~\ref{lem:Lcoverings}.
Only finitely many lattice points are omitted. Their disks lie in a compact
subdisk, where the test function $P_n(w)=w^n/n!$ controls their measures
by $\|D^n\|^q$, as in the preceding proof. We take the radius small enough
that $3\delta<\delta(n)$; the averaging criterion is unchanged by this choice.
By Proposition \ref{At1-pp}, 
we obtain
$$
\|f_t\|_{A^p_\omega}\lesssim \Big(\sum_{j=1}^{\infty}|\lambda_j|^p \Big)^{1/p}.
$$ 
Thus, the boundedness of $ D^n: A^p_\omega \longrightarrow L^q_{\mu(n)}$ gives
$$ 
	\|D^n f_t\|_{L^q_{\mu(n)}}^q\lesssim \|D^n \|_{A^p_\omega}^q\cdot\|\lambda\|^q_{\ell^p},
$$
that is,
$$
	\int_{\mathbb{D}}{\Big|\sum_{\substack{j=1}}^{\infty}\lambda_j   \  r_j(t) \, k_{p,z_j}^{(n)}(z)\Big|^q \omega(z)^{q/2}\,\,R(z)^{nq}\, d\mu(z)}\lesssim \|D^n \|_{A^p_\omega}^q\cdot \|\lambda\|^q_{\ell^p}.
$$
Integrating with respect to $t$ from 0 to 1, applying Fubini's theorem and invoking Khinchine's inequality (see \cite{Lue1}), we obtain
\begin{equation}\label{codiff1}
\int_{\mathbb{D}}{\left(\sum_{\substack{j=1}}^{\infty}|\lambda_j |^2\,| k_{p,z_j}^{(n)}(z)|^2\right)^{q/2} 
\omega(z)^{q/2}\,\,R(z)^{nq}\,d\mu(z)}\lesssim\|D^n \|_{A^p_\omega}^q\cdot  \|\lambda\|^q_{\ell^p}.
\end{equation}
On the other hand, by Theorem \ref{nsl} (note that $\delta < \delta(n)$),
\[
| k_ {p,z_j}^{(n)}(z)| \, \omega(z)^{1/2} \,R(z)^{n}\, \gtrsim  \tau(z)^{-2/p} \mathcal{X}_j (z),\qquad z \in D_\delta(z_j),
\]
where $\mathcal{X}_j$ is the characteristic function of the set $ D_\delta(z_j)$. By Lemma \ref{lem:Lcoverings}, 
at most only $N$ sets $ D_\delta(z_j)$ overlap, hence, for any measurable function $F $ on 
$\D$ we have 
\begin{equation}
\sum_{j=1}^\infty |F(z)|^q \mathcal{X}_j(z) \leq N \bigg( \sum_{j=1}^\infty |F(z)|^2  \mathcal{X}_j(z) \bigg)^{q/2}.
\end{equation}
Thus
\begin{equation*}
\begin{split}
& \sum_{\substack{j=1}}^{\infty}|\lambda_j |^q  \, \tau(z_j)^{-2q/p} \mu(D_\delta(z_j))\lesssim 
\int_{\D}\sum_{j=1}^{\infty}|\lambda_j |^q  \, \tau(z)^{-2q/p } \mathcal{X}_j(z) \,d\mu(z)
\\
\lesssim &
\int_{\D}\sum_{j=1}^{\infty}|\lambda_j |^q  \, 
| k_{p,z_j}^{(n)}(z)|^q \, \omega(z)^{q/2} \,R(z)^{qn}  \mathcal{X}_j(z) \,d\mu(z)
\\
\leq & \max\lbrace 1, N^{1-\frac{q}{2}}\rbrace  \,\int_{\mathbb{D}}{\left(\sum_{\substack{j=1}}^{\infty}|\lambda_j |^2\,
|k_{p,z_j}^{(n)}(z)|^2\right)^{q/2} \omega(z)^{q/2}\,R(z)^{nq}\,d\mu(z)}
\lesssim \|\lambda\|^q_{\ell^p}.
\end{split}
\end{equation*}
Writing  $b_j = |\lambda_j|^q $  for $j \in \mathbb{N}_0$ , we have $\{ b_j\}_{j=1}^\infty \in \ell^{p/q}$,
and the previous estimate reads as
$$
\sum_{j=1}^{\infty} b_j  \, \tau(z_j)^{-2q/p } \mu(D_\delta(z_j)) < \infty,
$$
which implies, by the duality of $\ell^p$-spaces, the arbitrariness of the sequence 
$\lambda \in \ell^p$ and the positivity of the numbers $\tau(z_j)^{-2q/p } \mu(D_\delta(z_j))$,
$$
\big\{ \tau(z_j)^{-2q/p } \mu(D_\delta(z_j)) \big\}_{j=1}^\infty  \in \left(\ell^{p/q}\right)^{*}
= \ell^{p/(p-q)}.
$$
We apply the same argument with $3\delta$ in place of $\delta$.
Let $U=\bigcup_jD_\delta(z_j)$; the complement of $U$ is contained in a compact
subdisk. Therefore, using Lemma~\ref{lem:Lcoverings}, \eqref{eqn:asymptau}
and $2p/(p-q)=2+2q/(p-q)$, we get
\begin{equation*}
\begin{split}
& 	\int_{{U}} \left| \tau(z)^{-2} \mu(D_\delta(z))\right|^{p/(p-q)} dA(z)\\
\le & \sum_{j=1}^{\infty}\int_{D_\delta(z_j)} \left(  \tau(z)^{-2} \mu(D_\delta(z))\right)^{p/(p-q)} dA(z)
\\
\le & \sum_{j=1}^{\infty}\int_{D_\delta(z_j)} \tau(z)^{-2 - 2q/(p-q)} \mu(D_\delta(z) )^{p/(p-q)} dA(z)
\\
\le & \sum_{j=1}^{\infty}\Big( \tau(z_j)^{-2q/p} \mu(D_{{3\delta}}(z_j))\Big)^{p/(p-q)}
<\infty.
\end{split}
\end{equation*}
The integral over $\D\setminus U$ is finite by the compact-set
estimate above. This proves (i) $\Rightarrow$ (iii). Keeping the operator norm
in these estimates gives
$\|\widehat{\mu_\delta}\|_{L^{p/(p-q)}}\lesssim\|D^n\|^q$.

Finally, it remains to show that (iii) implies (ii). In fact, the boundedness of the differentiation operator $D^n$ can be seen  from the following  arguments: first, Lemma \ref{lem:subHarmP2}, Fubini's theorem and \eqref{eqn:asymptau} yield
\begin{equation}\label{feq}
\begin{split}
\|f^{(n)}\|^q_{L^q_{\mu(n)}} &\lesssim\int_{\D}\left(\frac{1}{\tau(z)^{2}}\int_{D_{\delta/2}(z)}|f(\zeta)|^q\,
\omega(\zeta)^{q/2}\,dA(\zeta)\right) \,d\mu(z)
\\
&\lesssim \int_{\D}|f(\zeta)|^q\,\omega(\zeta)^{q/2}\left(\int_{D_\delta(\zeta)}\tau(z)^{-2}d\mu(z)\right) dA(\zeta)
\\
&\lesssim \int_{\D}|f(\zeta)|^q\,\omega(\zeta)^{q/2}\tau(\zeta)^{-2}\mu(D_{\delta}(\zeta)) dA(\zeta),
\end{split}
\end{equation}
and second, by Hölder's inequality and assumption (iii), we have
\begin{equation}\label{e:est3}
\begin{split}
	\|f^{(n)}\|^q_{L^q_{\mu(n)}} &\lesssim\left( \int_{\D}|f(\zeta)|^p\,\omega(\zeta)^{p/2}dA(\zeta)\right)^{q/p} \\
	&\qquad \times \left(\int_{\D}\Big(\tau(\zeta)^{-2}\mu(D_\delta(\zeta))\Big)^{p/(p-q) }dA(\zeta)\right)^{(p-q)/p } \\
&\lesssim \|f\|^q_{A^{p}_\omega}.
\end{split}
\end{equation}
Hence,  $D^n : A^p_{\omega} \rightarrow L^q_{\mu(n)} $ is bounded. 

Let us proceed to the compactness of $D^n$. 
 Let $\{f_m\}_{m=1}^\infty\subset  A^p_\omega$  be a bounded sequence converging to zero uniformly on compact subsets of $\D$ and let $\{z_j\}_{j=1}^\infty$ be a $(\delta,\tau)$-lattice from Lemma \ref{lem:Lcoverings}.  
It suffices to show that 
\begin{equation}
\lim_{m\rightarrow\infty}\|f^{(n)}_m\|^q_{L^q_{\mu(n)}} =0.    \label{JT101}
\end{equation}
We write $K_j = \{ |z|\le 1-1/j\}$, denote by $\mu_j$ be the restriction of the 
measure  $\mu$ to the set $\D\setminus K_j$, and define the function
$$
	\tilde{\mu}_{j,\delta}(\zeta):=\frac{\mu_j(D_\delta(\zeta))}{\tau(\zeta)^{2}},\quad \zeta \in \D.
$$ 
Then,
\begin{equation}
\begin{aligned}
& \int_{\D} |f^{(n)}_m(z)|^q\, \om(z)^{q/2}\, \,R(z)^{nq}\,d\mu(z)
\\
= & \left(\int_{K_j}+ \int_{\D\setminus K_j} \right)|f^{(n)}_m(z)|^q\, \om(z)^{q/2}\,\,R(z)^{nq}\, d\mu(z)
=  I_1 + I_2.
\end{aligned}   \label{JT102}
\end{equation}
It is plain  that  $I_1$ tends to zero as $m \to \infty$, since $f_m$  and thus also
$f_m^{(n)}$  tend to zero on uniformly on compact subsets of the disc. As for $I_2$, we notice that 
$\tilde \mu_{j,\delta} \to 0$ pointwise, as $j\to\infty$, hence, by the dominated convergence 
theorem,
\begin{equation}
\| \tilde{\mu}_{j,\delta}\|_{L^{p/(p-q)}}^{p/(p-q)} = 
\int_{\D}\left(\frac{\mu_j(D_\delta(\zeta))}{\tau(\zeta)^{2}} \right)^{p/(p-q)} dA(\zeta)
\to 0  \ \ \  \ \mbox{as} \ j \to \infty.
\end{equation}
Thus,  similarly to~\eqref{e:est3}, we have
\begin{equation*}
\begin{aligned}
I_2 &=\int_{\D} |f^{(n)}_m(z)|^q \, \om(z)^{q/2}\,\,R(z)^{nq}\, d\mu_j(z)
\\
&\lesssim\left( \int_{\D}|f_m(\zeta)|^p\,\omega(\zeta)^{p/2}dA(\zeta) \right)^{q/p}\\
&\qquad \times
\left(\int_{\D}\left(\frac{\mu_j(D_\delta(\zeta))}{\tau(\zeta)^{2}} \right)^{p/(p-q)} dA(\zeta)\right)^{(p-q)/p } 
\\
&\lesssim \sup_{m}\|f_m\|^q_{A^p_{\om}}\, \| \tilde{\mu}_{j,\delta}\|_{L^{p/(p-q)}}
\to 0 
\end{aligned}
\end{equation*}
as $j\to \infty$. In view of \eqref{JT102}, we see that \eqref{JT101} holds.
\end{proof}

The following theorem characterizes the bounded and compact operators  $D^n : A^p_\om \to L^q_{\mu(n)}$  when $p=\infty$ and $0<  q <\infty.$ The proof is a simple modification of that of Theorem \ref{thm:diff2} and is thus left to the reader.

\begin{thm}\label{thm:diff3}
Let $0<q <\infty$, $n\in \mathbb{N}_0$, $\omega\in{\mathcal W}$, $\delta \in (0, \delta(n))$ and let $\mu$
be a positive Borel measure. Then, the following conditions are equivalent:

\smallskip

\noindent {\rm (i)}   The  operator $ D^n : A^\infty_{\omega} \rightarrow L^q_{\mu(n)} $ is bounded. 

\smallskip

\noindent {\rm (ii)} The  operator $ D^n : A^\infty_{\omega} \rightarrow L^q_{\mu(n)} $ is compact.

\smallskip

\noindent {\rm (iii)} The average function satisfies $ \widehat{\mu_{\delta}} \in L^{1} .$
\end{thm}

\section{Proof of Theorem \ref{main1} on boundedness and compactness of weighted compositions operators} \label{proof of main1}

In this section we give the proof of Theorem \ref{main1} in several parts. 

\begin{proof}[Proof of Theorem \ref{main1}.(i), boundedness.]
We first assume that, for a given analytic function $u$,  the operator $D^n_{\phi,u}$ is bounded 
from $A^p_{\om}$ to $A^q_{\om}$ and the indices satisfy $0< p\le q<\infty.$ 
Since the kernel $k_{p,z}$ is normalized in $ A^p_{\om}$  for all $z \in \D$, we find a constant
$C > 0$ such that 
\[
\|D^n_{\phi,u} k_{p,z}\|^q_{A^q_{\om}} \leq C \|k_{p,z}\|^q_{A^p_{\om}} = C ,
\]
which means that
\begin{equation}
B_{\phi,p,q}^n(|u|)(z) =  \int_{\D} |k^{(n)}_{p,z}(\phi(\zeta))|^q\, |u(\zeta)|^q\, 
\om(\zeta)^{q/2} \, dA(\zeta) \leq C  \ \ \ \text{for all} \ z \in \D,   \label{JT110}
\end{equation}
i.e. $ B_{\phi,p,q}^n(|u|) \in L^\infty$. 

To prove the converse, given $\phi$ and $u$, we introduce the Borel measure
\begin{equation}
	d\nu_{\phi,q}= \omega^{-q/2}\,R^{-nq}\,d\mu_{\phi,q},   \label{JT111}
\end{equation}
where $\mu_{\phi,q}$ is the pullback measure defined by
$$
	\mu_{\phi,q}(E) = \int_{\phi^{-1}(E)}|u(\zeta)|^q\,\omega(\zeta)^{q/2}\,dA(\zeta)
$$
for all Borel subsets $E$ of $\D$. {
The test \eqref{eq:compact-kernel-test} gives
$\mu_{\phi,q}(\D)\lesssim\|B^n_{\phi,p,q}(|u|)\|_{L^\infty}$,
so $\nu_{\phi,q}$ is locally finite.
The transform is then continuous on compact parameter disks, so its
essential and pointwise suprema agree.
Theorem~\ref{nsl} now gives, for $|z|\ge r_n$,
}
 
\begin{equation}\label{eqn:mB}
\begin{aligned}
& \tau(z)^{-2q/p}\nu_{\phi,q}(D_\delta(z))\lesssim  \int_{\D} |k^{(n)}_{p,z}(\zeta)|^q\, \om(\zeta)^{q/2}
\,R(\zeta)^{nq}\,d\nu_{\phi,q}(\zeta)
\\
=&  \int_{\D} |k^{(n)}_{p,z}(\zeta)|^q\,  d\mu_{\phi,q}(\zeta) 
= \int_{\D} |k^{(n)}_{p,z}(\phi(\zeta))|^q\,  |u(\zeta)|^q\,\omega(\zeta)^{q/2}\,dA(\zeta)\\ =& B^n_{\phi,p,q}(|u|)(z).
\end{aligned}
\end{equation}
Therefore, by our assumption, we get that the function 
$$
	z \mapsto \tau(z)^{-2q/p}\nu_{\phi,q}(D_\delta(z))
$$
belongs to $L^{\infty}$ {
near the boundary. On the remaining
compact set this follows from local finiteness of $\nu_{\phi,q}$.
Thus Theorem~\ref{thm:diff1} shows that
$D^n:A^p_\omega\to L^q_{\nu_{\phi,q}(n)}$ is bounded, and hence
}

\[
	\int_{\D} | f^{(n)}(\zeta)|^q\, \om(\zeta)^{q/2}\, \,R(\zeta)^{nq}\,d\nu_{\phi,q}(\zeta) \lesssim \|f\|^{q}_{A^p_{\om}}
\]
for all $f \in A_\omega^p$. 
On the other hand,
\begin{equation}\label{mBB}
\begin{aligned}
\|D^n_{\phi,u} f\|^q_{A^q_{\om}}&=\int_{\D} |f^{(n)}(\phi(\zeta))|^q\,|u(\zeta)|^q \om(\zeta)^{q/2}\, dA(\zeta)\\
&=\int_{\D} |f^{(n)}(\zeta)|^q\,d\mu_{\phi,q}(\zeta)\\
&=\int_{\D} |f^{(n)}(\zeta)|^q\,\om(\zeta)^{q/2}\,R({\zeta})^{nq}\,d\nu_{\phi,q}(\zeta)\lesssim \|f\|^{q}_{A^p_{\om}}.
\end{aligned}
\end{equation}
This implies that the operator $D^n_{\phi,u}$  is bounded. 

{
For the norm estimate in \eqref{e:norm1}, normalized kernel testing gives
$$
\|B^n_{\phi,p,q}(|u|)\|_{L^\infty}\le\|D^n_{\phi,u}\|^q.
$$
Conversely, \eqref{eqn:mB} controls the averaging criterion near the boundary,
and \eqref{eq:compact-kernel-test} controls it on the remaining compact set,
both by $\|B^n_{\phi,p,q}(|u|)\|_{L^\infty}$.
The estimate \eqref{JT54} and \eqref{mBB} therefore give
$$
\|D^n_{\phi,u}\|^q\lesssim\|B^n_{\phi,p,q}(|u|)\|_{L^\infty}.
$$
}

\end{proof}

\begin{proof}[Proof of Theorem \ref{main1}.(i), compactness.]
Assume first that  the operator $D^n_{\phi,u}$ is compact from $A^p_{\om}$ into $A^q_{\om},$ where $0< p\le q<\infty.$ 
So, since $k_{p,z}$ converges  to zero uniformly on compact subsets of $\D$ as $|z| \to 1$  (see \cite[Lemma 2.5]{Hi}), we
find that $\|D^n_{\phi,u}(k_{p,z})\|^q_{A^q_{\om}} \to 0 $ as $z$ tends to the boundary. By \eqref{JT110}, 
there holds   
\begin{equation*}
	B^{n}_{\phi,p,q}(|u|)(z)
	=\|D^n_{\phi,u} k_{p,z}\|^q_{A^q_{\om}}, \ \ \ z \in \D.
\end{equation*}
This shows that $B^{n}_{\phi,p,q}(|u|)(z)$ converges to zero as $|z|\to 1$.

For the converse, the assumed limit makes $B^n_{\phi,p,q}(|u|)$
bounded on some annulus near the boundary. By \eqref{eq:annular-kernel-test}
and Tonelli's theorem, $\mu_{\phi,q}(\D)<\infty$, and hence $\nu_{\phi,q}$
is locally finite. Now \eqref{eqn:mB} implies that $\tau(z)^{-2q/p}\nu_{\phi,q}(D_\delta(z))$ converges to zero as $|z|\to 1^-.$ Therefore, by Theorem \ref{thm:diff1}, $D^n: A^p_\omega\rightarrow L^q_{\nu_{\phi,q}(n)}$ is compact, and so, for any {bounded} sequence $\{f_m\}$ in $A^p_{\om}$ that converges to zero uniformly on compact subsets of $\D,$ we have 
\begin{equation}\label{eqn:lz}
\begin{aligned}
	\lim_{m\to +\infty}\int_{\D} |f^{(n)}_m(\zeta)|^q\, \om(\zeta)^{q/2}\,R(\zeta)^{nq}\, d\nu_{\phi,q}(\zeta) = 0.
\end{aligned}
\end{equation}
Thus, using \eqref{mBB} with $f_m$ in the place of $f$ gives us
\begin{equation}\label{ffn}
\begin{aligned}
\|D^n_{\phi,u} f_m\|^q_{A^q_{\om}} =\int_{\D} |f^{(n)}_m(\zeta)|^q\, \omega(\zeta)^{q/2}\,R(\zeta)^{nq}\,d\nu_{\phi,q}(\zeta) \longrightarrow 0
\end{aligned}
\end{equation}
as $m\to \infty$, which shows the compactness.
\end{proof}

\begin{proof}[Proof of Theorem \ref{main1}.(ii), the case $0<q<p < \infty$.]
Let us assume that the operator $D^n_{\phi,u}$ is bounded from $A^p_\omega$ to $A^q_\omega$.
Then, using \eqref{mBB}, it follows that $D^n:A^p_{\om}\rightarrow L^q_{\nu_{\phi,q}(n)}$ is bounded. Therefore, by  Theorem \ref{thm:diff2}, the operator $D^n: A^p_\omega\rightarrow L^q_{\nu_{\phi,q}(n)}$ is compact. This, together with the identity in \eqref{ffn}, shows that 
$$
\lim_{{m}\to\infty}\|D^n_{\phi,u} f_m \|_{A^q_{\om}}=0,
$$
for any bounded sequence $\{f_m\}$ in $A^p_{\om}$ converging to zero uniformly on compact subsets of $\D$. Thus, the operator   $D^n_{\phi,u}$ is compact.

It remains to prove that $D^n_{\phi, u}: A^p_\omega\to A^q_\omega$ is bounded if and only if
\begin{equation}\label{e:cond}
	B^n_{\phi,p,q}(|u|)\in L^{p/(p-q)}(\D, d\lambda),
\end{equation}
where $d\lambda = \tau^{-2} dA$. Suppose first that \eqref{e:cond} holds. The test \eqref{eq:compact-kernel-test} gives $\mu_{\phi,q}(\D)\lesssim\|B^n_{\phi,p,q}(|u|)\|_{L^{p/(p-q)}(d\lambda)}$.
Thus $\nu_{\phi,q}$ is locally finite, and its averaging function belongs
to $L^{p/(p-q)}$ on compact subdisks. On $|\zeta|\ge r_n$,
\eqref{eqn:mB} gives 
\begin{equation*}
\begin{aligned}
& \int_{{\{|\zeta|\ge r_n\}}}\Big(\tau(\zeta)^{-2}\nu_{\phi,q}\left(D_\delta(\zeta)\right)\Big)^{p/(p-q)} \, dA(\zeta) \\
= &
\int_{{\{|\zeta|\ge r_n\}}}\Big(\tau(\zeta)^{-2q/p}\nu_{\phi,q}\left(D_\delta(\zeta)\right)\Big)^{p/(p-q)} \, d\lambda(\zeta)
\\
\lesssim &
\int_{{\{|\zeta|\ge r_n\}}}B^{n}_{\phi,p,q}(|u|)(\zeta)^{p/(p-q)} \, d\lambda(\zeta)< \infty.
\end{aligned}
\end{equation*}
Thus, according to  Theorem \ref{thm:diff2},  $D^n:A^p_{\om}\rightarrow L^q_{{\nu_{\phi,q}(n)}}$  is bounded, that is, for all  
$f\in A^p_{\om}$  there holds
$$
\int_{\D} |f^{(n)}(\zeta)|^q\, \om(\zeta)^{q/2}\, R({\zeta})^{nq}\,d\nu_{\phi,q}(\zeta)\lesssim \|f\|^q_{A^p_{\om}}.
$$
We obtain the boundedness of the operator $D^n_{\phi,u}$ in the same way as in \eqref{mBB}.

Conversely, we assume that the operator $D^n_{\phi,u}: A^p_{\om}\to A^q_{\om}$ is bounded, when $0< q < p<\infty$.  
Then, by a calculation similar to \eqref{mBB}, 
the operator  $D^n: A^p_\omega\rightarrow L^q_{\nu_{\phi,q}(n)}$ is bounded.  By Theorem \ref{thm:diff2} we conclude that 
$ \widehat{\mu_{\delta}} \in L^{p/(p-q)}$ for the measure $\mu := {\nu}_{\phi,q}$. Lemma  \ref{lastL} 
implies that the Berezin transform  $G_{n,q}({\nu}_{\phi,q})$, see \eqref{JT106},  belongs to $L^{p/(p-q)}$.

On the other hand, we obtain by \eqref{eqn:mB} and  \eqref{eqn:Eq-NE1}, 
\begin{equation}\label{C2}
\begin{aligned}
& \int_{\D}G_{n,q}({\nu}_{\phi,q})(\zeta)^{p/(p-q)} \, dA(\zeta)\\
 = & 
\int_{\D}\Big(\tau(\zeta)^{2(1-q/p )}G_{n,q}({\nu}_{\phi,q})(\zeta)\Big)^{p/(p-q)} \, d\lambda(\zeta)
\\
= &\int_{\D} \left(\tau(\zeta)^{2(1- q/p )}  
\int_{\D} |k_{q,\zeta}^{(n)}(\xi) |^q \omega(\xi)^{q/2} R(|\xi|)^{nq}  d {\nu}_{\phi,q}(\xi) \right)^{p/(p-q)} \, d\lambda(\zeta)
\\ 
\asymp & \int_{\D}B^{n}_{\phi,p,q}(|u|)(\zeta)^{p/(p-q)} \, d\lambda(\zeta).
\end{aligned}
\end{equation}
We can thus  conclude  that $B^n_{\phi,p,q}(|u|)\in L^{p/(p-q)}(\D,d\lambda)$. 
By \eqref{C2} and Lemma \ref{lastL}, we have
\begin{equation}\label{bns}
\begin{split}
	\|B^n_{\phi,p,q}(|u|)\|_{L^{p/(p-q)}(\D, d\lambda)}
	&\asymp \|G_{n,q}({\nu}_{\phi,q})\|_{L^{p/(p-q)}(\D, dA)}\\
	&\asymp \|(\widehat{{\nu}}_{\phi,q})_{\delta}\|_{L^{p/(p-q)}(\D, dA)}.
\end{split}
\end{equation}
{
The quantitative estimate in the necessity proof of Theorem~\ref{thm:diff2},
together with \eqref{mBB}, gives
$$
 \|(\widehat{{\nu}}_{\phi,q})_\delta\|_{L^{p/(p-q)}(dA)}
 \lesssim\|D^n_{\phi,u}\|^q.
$$
Together with \eqref{bns}, this yields the lower bound.
}
  Finally, the upper bound follows from 
H\"older, Fubini and {Lemma~\ref{lem:subHarmP2}}:
\begin{equation*}
\begin{split}
\|D^n_{\phi,u} f \|^q_{A^q_\om}&=\int_{\D} |f^{(n)}(z)|^q\,d \mu_{\phi,q}(z)\\
&\le \int_{\D}\frac{\om(z)^{-q/2}}{\tau(z)^2R(z)^{qn}} \int_{D_{\delta/2}(z)} |f(\zeta)|^q\, \om(\zeta)^{q/2} dA(\zeta) \,d \mu_{\phi,q}(z)\\
&{\lesssim}\int_{\D} |f(\zeta)|^q\, \om(\zeta)^{q/2}  (\widehat{{\nu}_{\phi,q}})_{\delta}(\zeta)\,dA(\zeta)\\
&\le \|f\|^q_{A^p_\om}\,\|{(\widehat{{\nu}}_{\phi,q})_\delta}\|_{L^{p/(p-q)}(\D, dA)}.
\end{split}
\end{equation*}
\end{proof}

\begin{proof}[Proof of Theorem \ref{main1}.(ii), the case $0<q<p = \infty$.]The proof of this case is similar to the previous 
one. We omit the full details; the main difference is that Theorem \ref{thm:diff3} needs to be used instead of Theorem 
\ref{thm:diff2}.
\end{proof}

\end{document}